\documentclass[a4paper, 10pt, twoside]{article}

\usepackage{amsmath, amscd, amsfonts, amssymb, amsthm, latexsym, url, color, todonotes, bm, framed, rotating, enumerate} 
\usepackage{graphicx}
\usepackage[left=1in, right=1in, top=1.2in, bottom=1in, includefoot, headheight=13.6pt]{geometry}
\usepackage{mathtools}
\usepackage[all]{xy}
\usepackage{caption} %

\usepackage{marvosym}
\usepackage{tikz}
\usetikzlibrary{babel}
\usepackage{tikz-cd}
\usepackage{thmtools}
\usepackage{thm-restate}
\newcommand{\authormark}[1]{\textsuperscript{#1}}

\newcommand{\eliaMark}{*}
\newcommand{\mortenMark}{\ensuremath{\dagger}}

\newlength{\sprRuleWidth}
\newcommand{\sprrule}{\rule{\sprRuleWidth}{0.3pt}}

\newcommand{\corrsym}{\raisebox{0.15ex}{\small\Letter}}

\makeatletter
\renewcommand{\footnoterule}{%
  \kern-3pt\sprrule\kern 2.6pt%
}
\makeatother

\newlength{\corrindent}
\usepackage{tablefootnote}
\usepackage[section]{placeins}

\usepackage{threeparttable}
\usepackage{diagbox}

\usepackage[colorlinks,breaklinks=true]{hyperref}
\usepackage[figure,table]{hypcap}
\hypersetup{
	bookmarksnumbered,
	pdfstartview={FitH},
	citecolor={black},
	linkcolor={black},
	urlcolor={black},
	pdfpagemode={UseOutlines}
}
\makeatletter
\newcommand\org@hypertarget{}
\let\org@hypertarget\hypertarget
\renewcommand\hypertarget[2]{%
  \Hy@raisedlink{\org@hypertarget{#1}{}}#2%
} 
\makeatother 

\newtheorem{theorem}{Theorem}[section]
\newtheorem{lemma}[theorem]{Lemma}
\newtheorem{corollary}[theorem]{Corollary}
\newtheorem{proposition}[theorem]{Proposition}

\theoremstyle{definition}
\newtheorem{definition}[theorem]{Definition}
\newtheorem{notation}[theorem]{Notation}
\newtheorem{remark}[theorem]{Remark}
\newtheorem{example}[theorem]{Example}

\newtheorem{question}[theorem]{Question}

\newcommand{\xysquare}[8]{
\[\xymatrix{
#1 \ar@{#5}[r] \ar@{#6}[d] & #2 \ar@{#7}[d]\\
#3 \ar@{#8}[r] & #4
}\]
}

\newcommand{\bb}{\mathbb}

\newcommand{\comment}[1]{}

\renewcommand{\phi}{\varphi}

\newcommand{\roi}{\mathcal{O}}

\newcommand{\xto}{\xrightarrow}

\usepackage{calc} 
\usepackage{enumitem}

\newlist{caselist}{enumerate}{1}

\setlist[caselist]{%
  label=\textnormal{Case (\roman*)}, 
  align=left,                        
  leftmargin=*,                      
  itemsep=0pt                        
}

\renewcommand{\cal}{\mathcal}

\renewcommand{\tilde}{\widetilde}

\renewcommand{\ker}{\operatorname{Ker}}

\DeclareMathOperator{\Res}{Res}
\DeclareMathOperator{\per}{Per}
\DeclareMathOperator{\eind}{Eind}
\DeclareMathOperator{\ind}{Ind}

\DeclareMathOperator{\Aut}{Aut}
\DeclareMathOperator{\Char}{char}

\DeclareMathOperator{\Frac}{Frac}

\DeclareMathOperator{\Spec}{Spec}

\DeclareMathOperator{\Tor}{Tor}

\DeclareMathOperator{\Bl}{Bl}

\newcommand{\CH}{C\!H}

\newcommand{\rcoeq}[3]{\xymatrix{ #1\ar@/^3mm/[r]^f \ar@/_3mm/[r]_g & #2 \ar[l]_e\ar[r] & #3}}

\usepackage[bbgreekl]{mathbbol}
\DeclareSymbolFontAlphabet{\mathbbm}{bbold}

\usepackage{fancyhdr}

\usepackage{sectsty}
\sectionfont{\Large\sc\centering}
\partfont{\centering}

\begin{document}

\title{Stably $\bb A^1$-connected varieties that are not $\bb A^1$-connected}

\author{%
  Elia Fiammengo\authormark{\eliaMark}\,\textperiodcentered\,%
  Morten L\"uders\authormark{\mortenMark}%
}

\date{}

\maketitle

\begingroup
\makeatletter
\renewcommand{\@makefntext}[1]{\noindent#1}
\makeatother

\renewcommand\thefootnote{}
\footnotetext{%
  \footnotesize

  \noindent\sprrule\par
  \vspace{0.35\baselineskip}

  \noindent\corrsym\hspace{0.4em}Elia Fiammengo\par
  \noindent\hspace*{\corrindent}\texttt{elia.fiammengo@stud.uni-heidelberg.de}\par
  \vspace{0.35\baselineskip}

  \noindent\hspace*{\corrindent}Morten L\"uders\par
  \noindent\hspace*{\corrindent}\texttt{mlueders@mathi.uni-heidelberg.de}\par
  \vspace{0.35\baselineskip}

  \noindent\authormark{\eliaMark}\authormark{\mortenMark}\; Universit\"at Heidelberg, Mathematisches Institut,
  Im Neuenheimer Feld~205, 69120 Heidelberg, Germany\par
}%
\endgroup

\setcounter{footnote}{0}

\begin{abstract}
We show that there exist rationally connected smooth complex projective varieties which
admit a decomposition of the diagonal, but which are not universally $R$-trivial and therefore in particular not stably rational, answering a questions posed by Hotchkiss--Stapleton and Schreieder. In the language of $\bb A^1$-homotopy theory, this is equivalent to showing that there exist rationally connected smooth complex projective varieties which are stably $\bb A^1$-connected but not $\bb A^1$-connected. Without the assumption of rational connectedness, the existence of such examples has been observed by Asok. Furthermore, we show that there exists a variety that is is $p$-retract rational for all primes $p$ but which is not retract rational, answering a question posed by Scavia.
\end{abstract}
\begingroup

\smallskip

\par
\endgroup


\section{Introduction}
Let $k$ be a field and $X$ be a smooth projective $k$ variety.
$X$ is called rational if $X$ is birational to $\bb P^n$
and stably rational if $X\times \bb P^m$ is birational to $\bb P^n$ for some $m,n\geq 0$. $X$ is called retract rational if for some $n\geq \dim X$ there exist rational maps $f:X\dashrightarrow \bb P^n$ and $g:\bb P^n\dashrightarrow X$ such that the composition $g\circ f$ is the identity. All of these properties imply that $X$ is universally $R$-trivial, i.e. after passing to any field extension $L$ there exists an $L$-rational point and any two $L$-rational points can be connected by a chain of rational curves, and this obviously implies that the Chow groups of zero-cycles is universally trivial. This last property is equivalent to the existence of a decomposition of the diagonal.
$$\text{rational} \Rightarrow \text{stably rational} \Rightarrow\text{retract rational} \Rightarrow \text{universally $R$-trivial}\Rightarrow \text{universally $\CH_0$-trivial}. $$
The first implication is known to be strict by \cite{BCTSSD}. In this article we are concerned with the last implication. The last two properties are also studied, under a different name, in $\bb A^1$-homotopy theory. Assuming that $k$ is infinite and perfect with $\operatorname{cd}_2(k)<\infty$, a smooth projective $k$-variety $X$ is $\bb A^1$-connected if and only if it is universally $R$-trivial \cite[Cor. 2.4.4, Rem. 2.2.3, Rem. 2.4.8]{AsokMorelA1connected} and it is stably $\bb A^1$-connected if and only if it is universally $CH_0$-trvial \cite[Thm. 2.2.1, Lem. 2.1.2(2), Lem. 2.1.3]{AsokA1connected}. 
$$
\xymatrix{
\text{universal R-triviality} \ar@{<=>}[d] \ar@{=>}[r] & \text{universal $\CH_0$-triviality}\ar@{<=>}[d]\\
\text{$\bb A^1$-connected} \ar@{=>}[r]          & \text{stably $\bb A^1$-connected}}
$$
Asok has observed that the lower horizontal implication is strict in the following two situations: Barlow surfaces admit a decomposition of the diagonal \cite[Cor. 2.2]{Voisin_Cubics2017}, but, having Kodaira dimension $\kappa(X)>-\infty$, they cannot be rationally connected and therefore not universally $R$-trivial. Further, using a construction of Parimala \cite[Thm. 3]{Parimala}, Asok exhibited a smooth projective homogeneous variety in characteristic zero with universally trivial ${CH}_0$ but which has no rational point, which by definition means that it is not universally R-trivial \cite[Ex. 4.19]{Asokbrationalinvariants}. This leaves the following question open:
\begin{question}\label{question:1}
    Does there exist a rationally connected smooth projective variety over an algebraically closed field (and in particular admitting a rational point) which is universally $\CH_0$-trivial, but which is not universally $R$-trivial? 
\end{question}

This question is for example pointed out in \cite[Sec. 1.3]{HotchkissStapleton}. As stably rational varieties are universally R-trivial \cite[Thm 3.7]{CTanyfields}, Question \ref{question:1} is is a refinement of the following well known question.

\begin{question}\label{question:2}\cite[Question 11.1]{Schreiedersurvey}\cite[Problem 1.1]{PP} Is there a rationally connected smooth complex projective variety which
is universally $CH_0$-trivial, but which is not stably rational?
\end{question}
We answer Question \ref{question:1}, and hence also Question \ref{question:2}, positively. 

\begin{restatable}{theorem}{theoremmain}\label{theoremmain}
There exits a rationally connected smooth complex projective unirational weak conic bundle 
over $\bb P_\bb C^3$ that is stably $\bb A^1$-connected but not $\bb A^1$-connected.
\end{restatable}
The example of Theorem \ref{theoremmain} does not admit unirational parametrisations of coprime, in fact only of even degree. Yang--Yu--Zhu construct in \cite{YangYu2025} a two dimensional family of cubic threefolds which admit coprime unirational parametrisations and ask the following related question. 
\begin{question}\cite[Question 1.4]{YangYu2025}\cite[Page 1620]{Voisin_Cubics2017}\label{question:yangyu}
    Is there a smooth complex projective variety admitting unirational parametrisations of coprime degrees which is not stably rational?
\end{question}
A common generalisation of the existance of coprime unirational parametrisations and retract rationality is $p$-retract rationality, where $p$ is a prime. This notion was introduced by Merkurjev \cite{Merkurjecpretract} and  prescribes the existance of a commutative diagram 
\[
\begin{tikzcd}
	& {X'} \\
	{\bb P^n} & X
	\arrow["g"', from=1-2, to=2-1]
	\arrow["f", from=1-2, to=2-2]
	\arrow["h", dashed, from=2-1, to=2-2]
\end{tikzcd}
\]
where $X'$ is a $k$-variety, $p\nmid \deg(f)$ and $h$ and $g$ are composable (i.e. $h$ is defined at the image under $g$ of the generic point of $X'$). It is not difficult to see that there are the following implications: 
$$
\xymatrix{
\text{retract rationality} \ar@{=>}[d] \ar@{=>}[r] & \text{universal $R$-triviality}\ar@{=>}[d]\\
\text{$p$-retract rationality for all primes $p$} \ar@{=>}[r]          & \text{universal $CH_0$-triviality}}
$$
Scavia proves in \cite{Scaviapretract} that the left vertical implication is an equivalence for algebraic tori and poses the following question.
\begin{question}\cite[Introduction]{Scaviapretract}\label{question:scavia}
    Is there a variety that is is $p$-retract rational for all primes $p$ that is not retract rational?
\end{question}
We answer Question \ref{question:yangyu} and Question \ref{question:scavia} positively.
\begin{restatable}{theorem}{theoremmaincpup}\label{theoremmain2}
There exits a rationally connected smooth complex projective $7$-fold that admits coprime unirational parametrisations and is $p$-retract rational for all primes $p$ but is not $\bb A^1$-connected.
\end{restatable}

Furthermore, we show that there are smooth Fano hypersurfaces of arbitrary high degree
which admit a decomposition of the diagonal. 
\begin{restatable}{theorem}{Fermatprimeproposition}\label{corollary:Fermatprime}
 Let $n\geq 2$, $\Char k\nmid d$. A Fermat hypersurface $F_{d,n}$ of degree $d$ and dimension $n$ satisfying $2d\leq n+4$ and $d$ prime admits a decomposition of the diagonal.
\end{restatable}

\subsection{Birational invariants}
A smooth proper variety $X$ admits a decomposition of the diagonal if and only if it is universally $\CH_0$-trivial if and only if its torsion order $\Tor(X)=1$. In analogy, we introduce in Definition \ref{def:Rnumber} the degree of $R$-triviality of $X$, denoted $R(X)$, which is equal to $1$ if and only if $X$ is universally $R$-trivial. The degree of $R$-triviality is a birational invariant for proper regular varieties by Lemma \ref{lemma:Runirational} and has similar specialisation properties as the torsion order (see Proposition \ref{proposition:specialisation}). Furthermore, by Lemma \ref{lemma_tor_divides_R},
$$\Tor(X)\mid R(X).$$
Theorems \ref{theoremmain} and \ref{theoremmain2} show that the degree of $R$-triviality can show that a larger class of varieties is not retract rational than the torsion order. The two examples are very different: The first does not admit coprime unirational parameterizations, which is why we need more sophisticated techniques to show that its torsion order is equal to one, see below, while the second one does.

\subsection{Outline of the proof}
We discuss the example for which we verify the assertion of Theorem \ref{theoremmain}. Since being universally $\CH_0$-trivial and being universally $R$-trivial are invariant under birational transformations, we can, and in fact will need to, use different birational models of this example in order to show each desired property. Our starting point is the
Frobenius incidence variety $X_{5,2}$, which is the complete intersection of bidegree type $(1,2),(5,1)$ in $\bb P^3\times \bb P^3$ defined by the vanishing of the equations  \begin{align*}
    \left\{
    \begin{aligned}
        F_1 &= \sum_{i=0}^{n} x_i y_i^2 = 0, \\
        F_2 &= \sum_{i=0}^{n} y_i x_i^5 = 0
    \end{aligned}
    \right\}.
    \end{align*}
Degenerating $X_{5,2}$ over $W(\bar{\bb F}_2)$, we first show that the special fiber admits non-trivial tensor differential forms, i.e. $H^0((X_{5,2})_{\bar{\bb F}_2}, (\Omega_{X_{5,2}}^1)^{\otimes e})\neq 0$ for some $e>1$ (see Proposition \ref{prop:filtrationforms}). This is an obstruction to universal $R$-triviality and since being universally $R$-trivial is stable in families, we obtain that the generic fiber is not universally $R$-trivial over $\bb C\cong\overline{\Frac(W(\bar{\bb F}_2))}$. Considering $(X_{5,2})_{\bb C}$ as a weak conic bundle via the projection $(X_{5,2})_{\bb C}\to \bb P^3_{\bb C}$ to the $x$-coordinates, it follows from Tsen's theorem that it is rationally connected.

In order to show that $X_{5,2}$, from now on considered over the complex numbers, has a universally trivial Chow group of zero-cycles, or, equivalently, that the torsion order $\Tor(X_{5,2})$ is equal to $1$, we use the following birational model: let $$X=F_{9,2}\times F_{9,2}\subset \bb P^3_{\bb C}\times \bb P^3_{\bb C}$$
be a product of two Fermat hypersurfaces of degree $9$ in $\bb P^3_{\bb C}$, let $\Gamma=\mu_9^4/\mu_9$, and consider the actions by the groups $G=\Gamma^2$ and $H=\{(\zeta,\zeta^5\;|\;\zeta\in \Gamma\}\subset G$ on $X$. Then one can see that  $$X_{5,2}\sim_{\mathrm{bir}}X/H$$
    and 
    $$X/G\sim_{\mathrm{bir}} \bb P^2\times \bb P^2$$
    (see Proposition \ref{proposition:quotientoffermats} and Lemma \ref{lemma_rational_fermat_quotiens}).
The proof is now motivated by a method developed by Inose--Mizukami \cite{InoseMizukami}, and further refined by Barlow \cite{Barlowsurfaces}, to show that certain smooth complex projective surfaces of general type $S$ with $p_g(S)=0$ satisfy $\CH_0(S)\cong \bb Z$ and therefore Bloch's conjecture. The difference is that we need the Chow group of zero-cycles to be universally trivial, and therefore the class of varieties satisfying it must be smaller. In particular, for $X_{5,2}$ the same method works. Its key idea is to reduce the calculation of the torsion order of a quotient to the calculation of the action of characters on the Chow groups of zero cycles of the variety the quotient is taken of. More precisely, in our context, it suffices to show that $\Tor(X_G)|1$, which holds since $X_G$, which is a desingularisation of $X/G$, is rational, and that $e_\chi A_0(X_L)=0$ for every $L/\bb C$ and every nontrivial character $\chi$ with $\chi|_H=1$ with associated action $e_{\chi}$ (see Proposition \ref{prop:charactercrit}). More generally, using the same method, we expect that one can prove the following Bloch conjecture type result (for more details on this connection see Section \ref{section_bloch_conj}), whose assumptions are satisfied by $X_{5,2}$.

\begin{restatable}{conjecture}{cohomologicalcriterion}\label{theorem:cohomologicalcriterion}

    Let $X=\prod_j^m F_{d,n_j}$ be a product of Fermat hypersurfaces of dimension $n_j$ and take a subgroup $H\subset \prod_j^m\mu_d^{n_j+2}/\mu_d$. Let $X_H$ be a smooth projective model of $X/H$. Then 
     \[
     H^i(X_H,\cal O_{X_H})=0\,\,\,\text{for all}\,\,\,i\geq 1\,\,\,\iff\,\,\,\Tor^{\bb Z[\frac{1}{d}]}(X_H)=1.
     \]
\end{restatable}
We do not know the precise class of varieties for which Theorem \ref{theorem:cohomologicalcriterion} should hold.

As already mentioned, the proof of Theorem \ref{theoremmain2} uses coprime unirational parametrisations in order to show that a certain sevenfold $X$ satisfies $\Tor(X)=1$. In order to show that $R(X)>1$, we use a version of Schreieder's celebrated \cite[Prop. 3.1]{SchreiederAMS} which works for the $R$-number instead of the torsion order. This version does not require that there exists one nontrivial unramified cohomology class which vanishes along all exceptional divisors of an alteration or resolution but only requires a family of unramified cohomology classes such that for point in the exceptional divisor there exists one whose restriction to it vanishes (for a more precise statement see Theorem \ref{theorem:lessvanishing}).

\subsection{Structure of the article and further results}
In Section \ref{section_preliminaries} we recall basic facts about torsion orders, universal $\CH_0$-triviality and universal $R$-equivalence. Furthermore, we introduce as an analogue of the torsion order a notion called the degree of $R$-triviality, denoted $R(-)$, which is a birational invariant for smooth proper varieties. It measures how far a variety is from being universally $R$-trivial. For a proper variety $X$ this satisfies $\Tor(X)\mid R(X)$
(see Lemma \ref{lemma_tor_divides_R}). Theorem \ref{theoremmain} tells us in particular, that these two notions are not equivalent.

In Section \ref{sect:obstrcution} we first recall obstructions to universal $\CH_0$ and universal $R$-triviality which use differential forms. Then we introduce an obstruction to the latter which uses unramified cohomology.

In Section \ref{section:Torsion orders of fibrations} we prove that for a dominant morphism $f:X\to B$ of proper $k$-varieties with $B$ smooth and $\Tor(X)<\infty$, we have that $$\Tor(X)\;|\;\Tor(B)\Tor(X_{\eta_B}),$$ where $X_{\eta_B}$ denotes the the generic fiber of $f$. 
This proposition implies that $\Tor(X_{5,2})\mid 2$. In order to show that $\Tor(X_{5,2})=1$ it therefore remains to show that it is odd.
In Section \ref{section_torsion_order_of_quotients} we develop the main technical ingredients needed to show that $\Tor(X_{5,2})$ is odd. The main result is Proposition \ref{prop:charactercrit} which is a character refinement of a criterion, which, as mentioned above, goes back to Inose--Mizukami and applies not just to $\CH_0$-triviality but universal $\CH_0$-triviality. 
In Section \ref{section_Frob_incidence_var} we recall the definition of Frobenius incidence varieties and prove that they may admit global tensor differential forms. We then show that they are birational to quotients of products of Fermat hypersurfaces. Then we recall the Shioda--Katsura construction which allows to carry out inductive arguments for, among others, character calculations for Fermat hypersurfaces.
In Section \ref{section_proof_main_thm} we put together the results of the previous sections and prove Theorem \ref{theoremmain}.
In Section \ref{section_hypersurf_with dod} we study the torsion order of Fermat hypersurfaces in more detail. 
In Section \ref{section_bloch_conj} we state Conjecture \ref{theorem:cohomologicalcriterion} and some other open questions.

\paragraph{AI Disclosure}

In order to find a rationally connected variety which is not universally $R$-trivial but universally $\CH_0$-trivial our goal was to use a criterion by Colliot-Th\' el\`ene which says that the existence of global tensor power differential forms obstructs universal $R$ triviality. In order to use this criterion, one has to degenerate such a variety to positive characteristic, where it is rationally connected but not separably rationally connected.
Through multiple exchanges with GPT $6$ (various models) we learned that the Frobenius incidence varieties introduced by Shimada in positive characteristics give many examples of rationally connected varieties that are not separably rationally connected (Proposition \ref{prop:filtrationforms}). In a separate series of exchanges we understood that such Frobenius incidence varieties can be realized as quotients of products of Fermat hypersurfaces (Section \ref{section:Frobenius incidence varieties as quotients of products of Fermat hypersurfaces}) and learned about the group theoretic method of Inose--Mizukami (Lemma \ref{lemma:blochenough}). Together with section \ref{section:Torsion orders of fibrations}, which was developed by us independently, these ingredients led us to many examples of universally $\CH_0$-trivial complex varieties and in particular some which are not universally $R$-trivial. GPT $6$ was used to explore examples and to understand the material throughout the project.  The writing of the manuscript was carried out exclusively
by the authors, who take full responsibility for its content.


\paragraph{Acknowledgements}
The first author acknowledges support by the Deutsche Forschungsgemeinschaft  (DFG) through the Collaborative Research Centre TRR 326 ``Geometry and Arithmetic of Uniformized Structures'', project number 444845124.
The second author is funded by the Deutsche Forschungsgemeinschaft (DFG, German Research Foundation), project number $557768455$ and by the Deutsche Forschungsgemeinschaft (DFG, German Research Foundation)
TRR 326 \textit{Geometry and Arithmetic of Uniformized Structures}, project number 444845124.
 
The project of the paper started at the Simons School and Workshop on Higher dimensional varieties Budapest in October 2026. The authors thank the organizers for the support and the stimulating environment of the conference. Furthermore, we thank Jan Lange for helpful discussions and comments and Stefan Schreieder for informing us that John Christian Ottem had independently found an answer to Question \ref{question:1}. We thank John Christian Ottem for explaining his example to us which uses coprime unirational parametrisations and the motivic volume and for encouraging us to put our results forward. The influence of the work of Stefan Schreieder and Jean-Louis Colliot-Thélène, especially in sections $2$ and $3$ will be self evident to the experienced reader.

\section{Preliminaries}\label{section_preliminaries}\label{section:preliminaries}

We recall central properties of universally $R$-trivial varieties and  universally $\CH_0$-trivial varieties. Throughout, let $k$ be a field.

\subsection{Universal $\CH_0$-triviality}
We say that a proper $k$-variety $X$ is $CH_0$-trivial if the degree morphism $\deg:CH_0(X)\to \bb Z$ is an isomorphism. 
Analogously one can consider for a commutative ring $A$ the group $CH_0(X,A):=CH_0(X)\otimes_\bb Z A$ and ask that the degree morphism with $A$-coefficients $\deg^A:CH_0(X,A)\to  A$ is an isomorphism. We denote $A_0(X,A):=\ker(\deg^A)$. We recall the universal variant of this notion. 
\begin{definition}\label{def:universalCH}
     An integral $k$-variety $X$ is universally $CH_0$-trivial with coefficients in a commutative ring $A$ if the degree map $\deg^A:CH_0(X_F,A)\to \ A$ is an isomorphism for all extensions $F/k$. For $A=\bb Z$ we will not specify $A$ in the notation and will say that $X$ is universally $CH_0$-trivial.
\end{definition}\label{lemma:equivaCH}
\begin{lemma} \cite[Lem. 1.3]{AuelCTParimala2017}\cite[Lem. 3.7]{LangeSchreieder2024}\label{lemma:equivaCH}
    Let $X$ be a smooth proper $k$-variety, denote $K=k(X)$ and consider the generic point $\delta$ of the diagonal $\Delta\subset X\times X$ as a $K$-point of $X$, i.e. $\delta\in X(K)$. The following conditions are all equivalent:
    \begin{enumerate}
        \item $X$ is universally $\CH_0$-trivial with coefficients in $A$.
        \item The degree morphism $\deg^A:CH_0(X_F,A)\to A$ is an isomorphism for all finitely generated field extensions $F/k$.
         \item $X$ has a zero-cycle in $CH_0(X,A)$ of degree $1$ and the degree morphism $\deg^A: \CH_0(X_K,A)\to A$ is an isomorphism.
        \item There exists a zero cycle $z\in CH_0(X,A)$ such that $z_K=[\delta]$ in $CH_0(X_{k(X)},A)$.
        \end{enumerate}
\end{lemma}
Motivated by condition $(iv)$ of Lemma \ref{lemma:equivaCH} one can consider the following notion, originally introduced in \cite{Bloch} and further studied in \cite{ChatzistamatiouLevine}, \cite{Schreieder2021} and \cite{LangeSchreieder2024}. 
\begin{definition}\label{definition_torsion_order}
    The $A$-torsion order $\Tor^A(X)$ of a $k$-variety $X$ is the minimum $n\in \bb N$ such that $n[\delta]=z_K\in CH_0(X_K,A)$ for some zero-cycle $z\in CH_0(X,A)$ of degree $n$ and infinite if no such $n$ exists. 
\end{definition}
\begin{lemma}\cite[Lem. 1.3]{AuelCTParimala2017} \cite[Lem. 3.7]{LangeSchreieder2024}\label{lemma:tormeasures}
    For a smooth proper variety $X$ the group $A_0(X,A)$ is $\Tor^A(X)$-torsion. In particular, $X$ is universally $CH_0$-trivial with coefficients in $A$ if an only if $\Tor^A(X)=1$. 
\end{lemma}

\begin{proposition}
    Let $k\subset K$ be a field extension with $k$ algebraically closed,
and let $X$ be a nonempty smooth proper $k$-variety. Then
\[
X\text{ is universally }\CH_0\text{-trivial}
\quad\Longleftrightarrow\quad
X_K\text{ is universally }\CH_0\text{-trivial}.
\]
\end{proposition}
This is proved in \cite[Lem. 1.11]{ChatzistamatiouLevine}. This can also be interpreted as a rigidity or descent property (see \cite[Prop. 5.3, Rem. 5.2]{ReichsteinScavia}).

\subsection{Universal R-triviality}
The notion of R-equivalence was introduced by Manin in \cite[Def. 2.1]{maninubics} to study cubic hypersurfaces over non-closed fields. 
\begin{definition}\cite[Def. 14.1]{ManinCucbicForms}
For a proper $k$-variety $X$, two points $x,y\in X(k)$ are called directly $R$-equivalent if there exists a $k$-morphism $\phi:\bb P^1_k\to X$ such that $\phi(1:0)=x$ and $\phi(0:1)=y$. Direct $R$-equivalence generates an equivalence relation on $X(k)$ called $R$-equivalence and the set of equivalence classes is denoted by $X(k)/R$.    
\end{definition}
The following notion of universal $R$-equivalence was first studied by Colliot-Th\'el\`ene--Sansuc in \cite[Prop. 21(ii)]{CTSansucRtrivilite} and coined $R$-trivial in \cite[Sec. 1]{MerkurjevRtrivial}. This is also the terminology used in \cite[Def. 3.2(i)]{CTanyfields}. We prefer the to include the term universal in analogy with the notion of universal $\CH_0$-triviality. In our exposition we loosely follow loc. cit..
\begin{definition}\label{def:universalR}
    A proper $k$-variety $X$ is called universally $R$-trivial if for every field extension $F/k$ the set $X(F)/R$ is a singleton, meaning that for every two points $x,y\in X(F)$ there exists a finite chain of $F$-morphisms $\bb P^1_F\to X_F$ connecting $x$ and $y$. 
\end{definition}

The following lemma is observed in \cite[Intro.]{Kollar2004}.
\begin{lemma}\label{lemma_specialisation_R_triviality}
Let $A$ be a discrete valuation ring with fraction field $K$
and residue field $k$, and let $X$ be proper over $A$.
Then reduction induces a specialisation map
\[
X_K(K)/R\longrightarrow X_k(k)/R.
\]
If moreover $A$ is henselian and $X$ is smooth over $A$,
then this map is surjective.
\end{lemma}

    \begin{proof}
Let $p_K,q_K\in X_K(K)$ be directly $R$-equivalent and let
$p,q\in X_k(k)$ be their reductions, which exist by properness.
Let $\bb P^1_A\dashrightarrow X$ be the rational map induced by
a $K$-morphism $\bb P^1_K\to X_K$ connecting $p_K,q_K$.

Then by resolution of indeterminacies of surfaces
\cite[tag 0C5H]{stacks-project} there are successive blow-ups
at closed points of the special fibre resolving this map.

The special fibre of the resulting surface contains a chain of
$\bb P^1_k$'s joining the reductions of the lifted endpoint
sections. Indeed, blow-ups at non-$k$-rational points do not
affect the chain, and at $k$-rational points the exceptional
$\bb P^1_k$ joins the strict transforms. The image of this chain
connects $p,q$. Thus reduction induces the claimed map.

If $A$ is henselian and $X$ is smooth over $A$, every $k$-point
lifts by Hensel's lemma, so the map is surjective.
\end{proof}

For the following lemma see also \cite[Thm. 8.5.1]{KahnSujathaDocumenta}.
\begin{lemma}\label{lemma:equivalentR}
    Let $X$ be a smooth proper $k$-variety, denote $K=k(X)$ and let $\eta$ denote the generic point of $X$. Then the following conditions are all equivalent:
    \begin{enumerate}
        \item $X$ is universally R-trivial.
        \item The set $X(F)/R$ is a singleton for all field extensions $F/k$.
        \item The set $X(F)/R$ is a singleton for all finitely generated field extensions $F/k$.
        \item The set $X(k(Y))/R$ is a singleton for all $k$-varieties $Y$.
        \item There exists a point $x\in X(k)$ such that $x_K=\eta$ in $X(K)/R$.
    \end{enumerate}
\end{lemma}
\begin{proof}
    The implications $(i)\Leftrightarrow (ii)\Rightarrow (iii)\Leftrightarrow (iv)$ are trivial. 

    $(iv)\Rightarrow (v)$ can be seen as follows: First apply $(iv)$ to $Y=\Spec k$ and then to $Y=X$. The first application implies the existence of a $k$-rational point $x\in X(k)$. The second application implies that $x_{K}\sim_R \eta$.

    $(v)\Rightarrow (ii)$ can be seen as follows: Let $p\in X(F)$. We are going to show that $p\sim_R x_F$. Since $X_F$ is smooth, $A=\roi_{X_F,p}$ is regular. Consider the fiber square
    $$\xymatrix{
X_{\Spec(\Frac(A))} \ar[d] \ar[r] &X_K\ar[d]\\
\Spec(\Frac(A)) \ar[r] &\Spec K.}$$
Then $x_K\sim_R \eta$ pulls back to $x_{\Frac(A)}\sim_R  \eta_{\Frac(A)}$. Now take the sequence of discrete valuation rings $B_0,\dots,B_d$
associated to a regular system of parameters $a_0,\dots,a_d$ of $A$,
namely
\[
B_i=\bigl(A/(a_0,\dots,a_{i-1})\bigr)_{(a_i)}.
\]
Then $\Frac(B_0)=\Frac(A)$,
$B_i/\mathfrak m_{B_i}=\Frac(B_{i+1})$ for $i<d$, and
the residue field of $B_d$ is $F$.
Considering the successive specialisations of the $R$-equivalence
of $x_{\Frac(A)}$ and $\eta_{\Frac(A)}$ along the squares
\[
\xymatrix{
X_{\Spec(\Frac(B_i))} \ar[d] \ar[r] & X_{\Spec(B_i)} \ar[d]\\
\Spec(\Frac(B_i)) \ar[r] & \Spec(B_i)
}
\]
gives the desired $R$-equivalence by
Lemma \ref{lemma_specialisation_R_triviality}.
\end{proof}

 In analogy with the torsion order of Definition \ref{definition_torsion_order}, which by Lemma \ref{lemma:tormeasures} measures how far is a variety from being universally $CH_0$-trivial, we introduce the following notions which serve the same purpose for universally R-trivial.
\begin{definition}\label{def:Rnumber}
    Let $X$ be a $k$-variety and assume that $X(k)\neq\emptyset$. The index of $R$-triviality $I_R(X)$ of $X$ is the greatest common divisor of the degrees of finite field extensions $F/k(X)$ such that $\eta_F=z_F\in X(F)/R$ for some point $z\in X(k)$ and infinite if no such field extension exists.\\
    The degree of $R$-triviality $R(X)$ of $X$ is the minimum of the degrees of finite field extensions $F/k(X)$ such that $\eta_F=z_F\in X(F)/R$ for some point $z\in X(k)$ and infinite if no such field extension exists.
\end{definition}
\begin{remark}
    For simplicity, whenever we consider the notions of Definition \ref{def:Rnumber} for a $k$-variety $X$ we always tacitly assume that $X(k)\neq \emptyset$.
\end{remark}
\begin{remark}
    The index of $R$-triviality should be compared to the index of $CH_0$-triviality $I_{CH_0}=\gcd\{[L:k(X)]\mid [\eta_L]=[z_L]\,\,\text{in}\,\,CH_0(X_L)\}$. Clearly $\Tor(X)=1$ if and only if $I_{CH_0}=1$, but these two quantities differ in general even for smooth complex rationally connected varieties. For an explicit example see Remark \ref{remark:AM}.
\end{remark}
\begin{lemma}
    A smooth proper $k$-variety $X$ is universally R-trivial if and only if $R(X)=1$.
\end{lemma}
\begin{proof}
    This follows from Lemma \ref{lemma:equivalentR}(v).
\end{proof}
\begin{lemma}\label{lemma_tor_divides_R}
    For a proper variety $X$ with $X(k)\neq \emptyset$ we have $\Tor(X)\mid I_R(X)\mid R(X)$. 
\end{lemma}
\begin{proof}
 The divisibility $I_R(X)\mid R(X)$ is trivial. In order to see that $\Tor(X)\mid I_R(X)$ note that for every finite field extensions $F/k(X)$ such that $\eta_F=z_F\in X(F)/R$ we get that $\eta_F$ and $z_F$ are connected by a rational curve in $X_F$ and therefore $\eta_F-z_F=0\in \CH_0(X_F)$. Pushing this relation forward to $X_{k(X)}$ gives $[F:k(X)]\eta_{k(X)}-[F:k(X)]z_{k(X)}=0\in \CH_0(X_{k(X)})$ and therefore $\Tor(X)\mid [F:k(X)]$. 
\end{proof}
For a generically finite dominat rational map $f:X\dashrightarrow Y$ between proper $k$-varieties \cite[Lem. 7.11]{Schreiedersurvey} 
says that $\Tor(Y)\mid \deg(f)\Tor(X)$. Likewise, we can show that under some minor assumptions the degree and index of $R$-triviality of Definition \ref{def:Rnumber} also posses this property.
\begin{lemma}\label{lemma:Runirational}
    Let $f:X\dashrightarrow Y$ be a generically finite dominant rational map between proper $k$-varieties. Assume that 
    at least one of the following two conditions is satisfied:
    \begin{enumerate}
        \item $X$ regular;\label{condition:kahnsujata}
        \item $f$ is a morphism.
    \end{enumerate}
    Then  
    \[
    I_R(Y)\mid \deg(f)I_R(X)\,\,\,\,\text{and}\,\,\,\,R(Y)\leq  \deg(f)R(X).
    \]
\end{lemma}
\begin{proof}
   Under the assumptions of the Lemma the (rational) morphism $f$ induces a map $f_*:X(K)/R\to Y(K)/R$ that is functorial for any field extension $K/k$, meaning the diagram 
   \[
   \begin{tikzcd}
	{X(k)/R} & {Y(k)/R} \\
	{X(K)/R} & {Y(K)/R}
	\arrow["{f_*}", from=1-1, to=1-2]
	\arrow[from=1-1, to=2-1]
	\arrow[from=1-2, to=2-2]
	\arrow["{f_{K*}}"', from=2-1, to=2-2]
\end{tikzcd}
\]
commutes. Note that if only condition (i) holds, then functoriality follows from Kahn--Sujata's \cite[Thm. 7.3.1(b)]{KahnSujathaDocumenta}) 
Let $F/k(X)$ be a finite field extension such that $(\eta_X)_F\sim_R z_F$ for some $z\in X(k)$. Then $f_{F*}((\eta_X)_F)\sim_R f_{F*}(z_F))= (\eta_Y)_F\sim_R f(z)_F$, where by abuse of notation we denote by $f(z)$ a representative of the class $f_*(z)$. Since $[F:k(Y)]= \deg(f)\cdot [F:k(X)]$ the claim follows. 
\end{proof}
\begin{lemma}\label{lemma:retractR}
    The degree and index of $R$-triviality are a stable birational invariants for smooth proper varieties. Moreover for any retract rational proper variety $X$ we have $R(X)=I_R(X)=1$.
\end{lemma}
\begin{proof}
    The first assertion immediately follows from Lemma \ref{lemma:Runirational}(i). For the second assertion it suffices to show that $R(X)=1$ but this holds since by definition we may consider an open subset of $X$ as a locally closed subset of $\bb P^n$, where we can connect points by rational curves and then push these back forward to $X$.  
\end{proof}

\begin{lemma}\label{lemma_coprime_p_retract_rat}
    Let $X$ be a $k$-variety and $f:\bb P_k\dashrightarrow X$ be a unirational parametrisation of degree $q$, then $f$ is $p$-retract rational for all $p$ coprime to $q$. In particular, if there exist coprime unirational parametrisations of $X$, then $X$ is $p$-retract rational for all $p$. 
\end{lemma}
\begin{proof}
    This follows immediately from the definition by restricting $f$ to a dense open subset on which it is defined.
\end{proof}
\begin{remark}
 Lemma \ref{lemma:retractR} and Lemma \ref{lemma_coprime_p_retract_rat} show the implications of the square in the following diagram:
 $$
 \xymatrix{
&  \text{retract rationality} \ar@{=>}[d] 
 \ar@{=>}[r] &  R=1  \ar@{=>}[d] 
 \\ 
 \text{coprime unirational parametrisations}    \ar@{=>}[r]& p\,\text{retract rationality}\,\,\forall p\,\,\text{prime} \ar@{=>}[r] & I_R=1
 }
 $$

\end{remark}
We next turn to the specialisation properties of universal $R$-triviality. This is also studied in detail by Hotchkiss--Stapleton in \cite[Sec. 8]{HotchkissStapleton}. The following proposition is stated for an equi-characteristic base in \cite[Lem. 8.2]{HotchkissStapleton} and for an arbitrary base by Colliot-Th\' el\`ene in \cite[Thm. 6.8]{CTanyfields}.

\begin{proposition}\label{prop_specialisation_universal_R_triviality}
    Universal $R$-triviality specialises in smooth families. More precisely, let $A$ be an arbitrary discrete valuation ring with residue field $k$ and function field $K$ and $X\to \Spec A$ be smooth projective. Let $X_k$ denote the special and $X_K$ the generic fiber of $X$. Then
    $$X_K \text{ is universally $R$-trivial } \Rightarrow X_k \text{ is universally $R$-trivial}. $$
    Furthermore, if $k$ is algebraically closed, then 
    $$X_{\bar K} \text{ is universally $R$-trivial } \Rightarrow X_k \text{ is universally $R$-trivial}. $$
\end{proposition}
\begin{proof}
  Let $L$ be a field extension of $k$. By inflation of local rings there is an unramified extension of discrete valuation rings $R'/R$ such that the residue field of $R'$ is $L$. Since $X_K$ is universally $R$-trivial, we may base change to $R'$ and further to the henselisation $R'^h$ of $R'$. The statement then follows from Lemma \ref{lemma_specialisation_R_triviality}.

  For the second statement note first that by Lemma \ref{lemma:equivalentR}, there exists an $\bar{x}\in X_{\bar{K}}(\bar{K})$ 
  such that $\eta_{X_{\bar{K}}}\sim_R \;\bar{x}_{{K(X_{\bar{K}})}}$. Now there exists a finite subextension $K\subset L\subset\bar K$ such that $\eta_{X_{L}}\sim_R \;\bar{x}_{{L(X_{L})}}$. Considering the base change of $X$ to a discrete valuation ring $B\subset  L$ which is the localisation at a maximal ideal of the integral closure of $A$ in $L$, the statement follows from the first statement proved above.
\end{proof}
The assumption on smoothness of the special fiber $X_k$ in Proposition \ref{prop_specialisation_universal_R_triviality} is important, as in general universal $R$- or $CH_0$-triviality do not specialise in proper flat families.
In order to use specialisation arguments, instead of universal $\CH_0$-triviality, one uses that the existence of a decompositon of the diagonal specialises in arbitrary flat families \cite[Lem. 2.4]{Schreieder2018_quadricbundles}, \cite{VoisinInventiones}; see also \cite[Lem 3.8]{LangeSchreieder2024} for a more general formulation of this property.
Instead of using universal $R$-triviality, we can use the invariants $R$ and $I_R$. The following propositon is inspired by loc.cit.. 
\begin{proposition}\label{proposition:specialisation}
    Let $A$ be an arbitrary discrete valuation ring with algebraically closed residue field $k$ and function field $K$ and $X\to \Spec A$ be flat and proper. Let $X_k$ denote the special and $X_{\bar K}$ the generic fiber of $X$. Assume that there exits s smooth proper model $X'$ of $X_{\bar K}$ which satisfies $R(X')=1$.
    Then for any reduced irreducible component $D$ of $X_k$ and for every $k$-point in the smooth locus $z\in X_k^{sm}(k)$ we have $\eta_D\sim_R z_{k(D)}$ in $X_k(k(D))$.
    In particular, if $X_k$ is integral then $R(X_k)=1=I_R(X_k)$.
\end{proposition}

\begin{proof}
By Lemma \ref{lemma:Runirational} we have
$R(X_{\bar K})=1$. Spreading out a chain joining the generic
point to a constant point and descending the data to a finite
extension of $K$, we may assume that there exists a dense
open subset $U\subset X_K$ such that any two points of $U$
over any field extension of $K$ are $R$-equivalent in $X_K$.

Indeed, replacing $A$ by a localisation of its integral
closure in this extension leaves the special fibre unchanged.
Set $B=\cal O_{X\times_A X,(\eta_D,z)}$, the ring
$B$ is regular with residue field $k(D)$. The two projections of $X\times_AX$
give $B$-points of $X$ whose generic points lie in $U$ and
are therefore $R$-equivalent.

Successively specialising along a regular system of parameters
of $B$ by Lemma \ref{lemma_specialisation_R_triviality}
gives $\eta_D\sim_R z_{k(D)}$, as desired.The last assertion follows by choosing a $k$-point in the
smooth locus of $X_k$.

\end{proof}

We next turn to the behavior of universal $R$-triviality under field extensions. 
\begin{lemma}\label{lemma_r_triviality_in_field_extensions}
Let $k\subset K$ be a field extension with $k$ algebraically closed,
and let $X$ be a nonempty proper $k$-variety. Then
\[
X\text{ is universally }R\text{-trivial}
\quad\Longleftrightarrow\quad
X_K\text{ is universally }R\text{-trivial}.
\]
\end{lemma}
\begin{proof}
    $\Rightarrow:$ This follows from the definition.

    $\Leftarrow:$ This is a standard spreading out argument applied to rational curves. Let us give the details. Let $x\in X(k)$ and $L/k$ an arbitrary field extension, and $p\in X(L)$. By definition, it suffices to show that $p$ is $R$-equivalent to $x_L$. Since $k$ is algebraically closed, $L\otimes_kK$ is an integral domain and therefore $E:=\Frac(L\otimes_kK)$ is a common field extension of $L$ and $K$:
  $$  \begin{tikzcd}
    & E & \\
    L \arrow[ur, no head] & & K \arrow[ul, no head] \\
    & k \arrow[ul, no head] \arrow[ur, no head] & 
\end{tikzcd}$$
Since $X_K$ is universally $R$-trivial. there exist morphisms $f_i:\bb P^1_E\to X_E$ connecting $p_E$ and $x_E$.
These morphisms spread out: there exists a finitely generated subalgebra $A\subset K$ and an element $0\neq g\in B=(L\otimes_kA)[\frac{1}{g}]$ such that the $f_i$ are defined over $B$. Specialising to a fiber over an $L$-rational point of $\Spec(B)$ then gives the required chain of rational curves connecting $p$ and $x_L$.
\end{proof}

\section{Obstructions to universal $R$-triviality}\label{sect:obstrcution}
\subsection{Differential forms}
Nonzero global differential forms are known to obstruct universal $CH_0$-triviality in characteristic zero by the work of Bloch-- Srinivas \cite[Thm. 3.13]{Voisinbook} (see also \cite[Thm 1.1]{Voisinbook}) and in positive characteristic by Totaro \cite[Lem. 2.2]{Totaro2016}. 
\begin{proposition}\label{prop:formsTor}
    Let $X$ be a smooth projective $k$-variety such that
    $H^0(X,\Omega^i_X)\neq 0$
    for some $i\geq 1$, then the following holds:
    \begin{enumerate}
        \item If $\mathrm{char(k)}=0$, then $\Tor(X)=\infty$; 
        \item If $\mathrm{char(k)}=p>0$, then $p\mid \Tor(X)$.
    \end{enumerate}
    In particular, in both cases, $\Tor(X)>1$.
\end{proposition}
\begin{proof}
    Assume that \[
N[\Delta_X]=X\times z+B
\in \mathrm{CH}^{\dim X}(X\times X),
\]
where \(B\) is supported on \((X\setminus U)\times X\) for some open $U\subset X$. Then $N[\Delta_X]=X\times z+B
\in \mathrm{CH}^{\dim X}(X\times X)$ acts on $H^0(X,\Omega^i_X)$ by zero, while $N[\Delta_X]$ acts as $N\cdot \mathrm{Id}$ and therefore in characteristic zero we get that no such $N$ can exist and in characteristic $p>0$ we get that $p\mid N$.
\end{proof}
The following proposition gives a similar, but different, obstruction to universal $R$-triviality in terms of global tensor differential forms. It is a variant of \cite[Prop. 3.30]{CTanyfields}.
\begin{proposition}\label{prop:formsRtriviality}
    Let $X$ be a smooth proper $k$-variety. If there are integers  $i,j\geq 1$ such that $H^0(X,(\Omega_X^i)^{\otimes j})\neq 0$ then the following holds
    \begin{enumerate}
        \item If $\mathrm{char(k)}=0$, then $I_R(X)=\infty$.
        \item If $\mathrm{char(k)}=p>0$, then $p\mid I_R(X)$.
    \end{enumerate}
\end{proposition}
\begin{proof}
First let $F/k$ be any field extension. Let $\omega\in H^0\!\left(X,(\Omega^i_{X/k})^{\otimes j}\right).$ An \(F\)-point \(a\colon\operatorname{Spec}F\to X\) gives, by pullback over \(k\), a tensor
\[
a^*\omega\in(\Omega^i_{F/k})^{\otimes_F j}.
\]
This tensor is constant on \(R\)-equivalence classes. More precisely, \(f\colon\mathbb P^1_F\to X_F\) be a morphism. Write \(\pi\colon\mathbb P^1_F\to\operatorname{Spec}F\) for the projection. The product description \(\mathbb P^1_F=\mathbb P^1_k\times_k\operatorname{Spec}F\) gives
\[
\Omega^1_{\mathbb P^1_F/k}
\simeq
\pi^*\Omega^1_{F/k}\oplus \mathcal O_{\mathbb P^1_F}(-2).
\]
Taking the \(i\)-th exterior power and then the \(j\)-th tensor power of the right hand side gives a direct sum whose first summand is \(\pi^*((\Omega^i_{F/k})^{\otimes_F j})\). Every other summand is a sum of copies of \(\mathcal O(-2m)\) with \(m\ge 1\), so it has no global sections. I.o.w.
$$H^0(\bb P^1_L,(\Omega^i_{\bb P_F/k})^{\otimes j})\cong (\Omega^i_{F/k})^{\otimes j}.$$
Thus \(f^*\omega=\pi^*\theta\) for some \(\theta\in(\Omega^i_{F/k})^{\otimes_F j}\). In particular, for every \(F\)-point of \(\mathbb P^1_F\), $x_F:\Spec F\to \bb P^1_F$, we get that \(x_F^*(f^*\omega)= \theta\).
$$\xymatrix{
 & \bb P^1_F \ar[dr]^f \ar[r]^-\pi & \Spec F \\
\Spec F \ar@/^3pc/[rru] \ar[dr] \ar[ur]^{x_F} \ar[rr] & & X\ar[ld] \\
& \Spec k  &}$$

Now let $F/k(X)$ be a finite field extension such that $\eta_F=x_F\in X(F)/R$ for some point $x\in X(k)$.
 By the previous paragraph, we have that
\[
\eta_F^*\omega=x_F^*\omega\in 
\Omega^1_{F/k}
.
\]
Since \(x_F\) factors through \(\operatorname{Spec}k\), $x_F^*\omega=0$. But \(\eta^*\omega\ne0\), since \(\omega\) is a nonzero section of a locally free sheaf on the integral variety \(X\). Now consider the pullback of $\eta^*\omega$ from $K$ to $F$, which must be zero. Then if $F/K$ is seeparable, then $\Omega^1_{K/k}\otimes_K F \xrightarrow{\ \sim\ }\Omega^1_{F/k}$. Therefore we obtain a contradiction if $\mathrm{char(k)}=0$ and therefore statement (i). If $\mathrm{char(k)}=p>0$, then this implies that that the extension $F/k(X)$ must be inseparable and therefore is of degree divisible by $p$.
\end{proof}
\subsection{Index obstructions}\label{section:Period-index}
Let $k$ be an algebraically closed field and $X$ a $k$-variety. For the function field $k(X)$ one can define unramified cohomology groups $H^i_{nr}(k(X), \mu_n^{\otimes j})$.
Throughout this section, the cohomology groups with coefficients
in $\mu_n^{\otimes j}$ are taken for $i>0$ and $n$ is assumed to be invertible in $k$.
These are stable birational invariants of $X$ \cite[Lem. 4.5]{Schreiedersurvey} and have the following functoriality properties: any finitely generated field extension $f:k(X)\hookrightarrow K$ induces a pullback \[
f^*:H^i_{nr}(k(X), \mu_n^{\otimes j})\to H^i_{nr}(K, \mu_n^{\otimes j})
\]
and if $K/k(X)$ is finite it also induces a pushforward 
\[
f_*:H^i_{nr}(K, \mu_n^{\otimes j})\to H^i_{nr}(k(X), \mu_n^{\otimes j}).
\]
In the latter case the two maps satisfy the push-pull identity $f_*\circ f^*=[K:k(X)]\cdot \mathrm{id}$ \cite[Prop. 4.7]{Schreiedersurvey}. The groups $H^i_{nr}(k(X), \mu_n^{\otimes j})$ are torsion and for a class $\alpha\in H^i_{nr}(k(X), \mu_n^{\otimes j})$ one can consider its order, which we call period 
$$\per(\alpha):=\mathrm{ord}(\alpha),$$ its index \[
\ind(\alpha):=\gcd\{[L:k(X)]\mid L/k(X)\,\,\text{finite},\,\, \alpha_L=0\}
\]
and its effective index (see also \cite[Def. 2.1]{Krashen2016})
\[
\eind(\alpha):=\min\{[L:k(X)]\mid L/k(X)\,\,\text{finite},\,\, \alpha_L=0\}.
\]
We have $$\per(\alpha)\mid \ind(\alpha)\mid \eind (\alpha)$$ and $\per(\alpha)$ and $ \ind(\alpha)$ have the same prime factors \cite[Lem. 2.1.1.3]{Lieblichcompositio}. Merkurjev's pairing has been introduced in \cite{Merkurjevpairing} as a bilinear pairing 
\[
\langle\_,\_\rangle_M :CH_0(X_F)\times H_{nr}^i(F(X_F)/F, \mu_n)\to H^i(F, \mu_n)
\]
for a smooth $k$-variety $X$ and an extension $F/k$. See \cite[\S 5]{Schreiedersurvey} for a complete treatment. 
Using the above pairing Schreieder observes in \cite[p. 29]{Schreiedersurvey} that the period of an unramified class $\alpha$ divides the torsion order, i.e.
$$\per(\alpha)\mid \Tor(X).$$ We recall the argument and show that it gives also information about the degree and index of $R$-triviality.
\begin{proposition}\label{proposition:perodindex}
    Let $k$ be an algebraically closed field and $X$ a smooth proper $k$-variety. For $\alpha\in H^i_{nr}(k(X), \mu_n)$ we have $\per(\alpha)\mid \Tor(X)$, $\ind(\alpha)\mid I_R(X)$ and $\eind(\alpha)\leq R(X)$.
\end{proposition}
\begin{proof}
Denote $Fk(X)$ and let $L/F$ be a finite extension such that $\delta_L$ is $R$ equivalent to $z_L$ for some $z\in X(k)$. It follows that $[\delta_L]=[z_L]$ in $\CH_0(X_L)$. By \cite[Prop. 4.7(a)]{Schreiedersurvey} we can pull $\alpha$ back to a unramified class $\alpha'\in H^i_{nr}(L(X_K)/L, \mu_n)$ and for $y\in X_{K}$ and $y'\in X_L$ mapping to it via the projection $X_L\to X_K$ we have the commutative diagram of rings 
\[
\begin{tikzcd}
	{\cal O_{X_K,y}} & {\kappa(y)} \\
	{\cal O_{X_L,y'}} & {\kappa(y')}
	\arrow[from=1-1, to=1-2]
	\arrow[from=1-1, to=2-1]
	\arrow[from=1-2, to=2-2]
	\arrow[from=2-1, to=2-2]
\end{tikzcd}
\]
and it shows $\alpha'|_{y'}=\Res_{{\kappa(y')}/{\kappa(y)}}\alpha|_{y'}=(\alpha|_{y})_{\kappa(y')}$. We conclude that \[
0=\langle [\delta_L]-[z_L], \alpha'\rangle_M  = \langle [\delta_L], \alpha'\rangle_M-\langle [z_L], \alpha'\rangle_M\stackrel{(1)}{=}\langle [\delta_L], \alpha'\rangle_M\stackrel{(2)}{=}(\langle [\delta_K], \alpha\rangle_M)_L\stackrel{(3)}{=}\alpha_L
\]
where $(1)$, $(2)$ and $(3)$ from the above discussion, note that in $(1)$ we also use that $\bar k=k$. 
\end{proof}
We illustrate Proposition \ref{proposition:perodindex} by calculating the degree and index of $R$-triviality of $X^n$ where $X$ is the smooth unirational threefold constructed by Artin--Mumford in \cite{ArtinMumford}. We recall the birational conic bundle model of $X$ constructed by Colliot-Thélène--Ojanguren \cite{CTOjanguren}.  Let $K=\mathbb C(\mathbb P^2)$ and let
$q,h_1,h_2\in\mathbb C[x_0,x_1,x_2]$ be homogeneous
polynomials of degrees $2,3,3$, respectively, such that:
\begin{enumerate}
    \item The conic $C=\{q=0\}$ and the cubic curves
    $E_i=\{h_i=0\}$, for $i=1,2$, are smooth.
    \item Each $E_i$ is tangent to $C$ at three distinct
    points, and the six tangency points are pairwise distinct.
    \item The curves $E_1$ and $E_2$ intersect transversally
    outside $C$.
\end{enumerate}
Let $\{l=0\}$ be a general tangent line to $C$ and set
$a=\frac{q}{l^2},    b_1=\frac{h_1}{l^3}$ and $b_2=\frac{h_2}{l^3}$.
Consider the symbols
\[
\beta_1=(a,b_1),\,\,\,\text{and}\,\,\,
    \beta_2=(a,b_2)\,\,\,
    \text{in}\,\, H^2(K,\mu_2).
\]
The Artin--Mumford threefold $X$ is birational to a conic
bundle over $\mathbb P^2$ whose generic fiber is the conic
\begin{equation}\label{eq:AM}
Q=\{u^2-av^2-b_1b_2w^2=0\}
\subseteq\mathbb P^2_K.
\end{equation}
Note that $Q$ is projective quadric associated to the quadratic form $\langle1,-a,-b_1b_2\rangle$, in particular $Q$ is the Severi-Brauer variety associated to the symbol $\beta_1+\beta_2\in H^2(K, \mu_2)$ (see also \cite[10.6]{CTsko}).
Denote by $f^*$ the pullback induced by the inclusion
$K\hookrightarrow\bb C(X)$. By \cite[Prop. 2.1, 3.1]{CTOjanguren}
\[
 0\neq f^*\beta_1=f^*\beta_2\,\,\,
\text{in}\,\, H^2_{nr}(\mathbb C(X)/\bb C,
   \mu_2).
\]
see also \cite[Prop. 9.5]{Schreiedersurvey} for a more recent account. 
\begin{lemma}\label{lemma:1}
   Let $F/\bb C$ be a field extension and let $Q$ be the
smooth conic associated to a class
$\gamma\in H^2(F,\mu_2)$. Then for every
$\alpha\in H^2(F,\mu_2)$ we have
    \[
\ind_{F(Q)}(\alpha_{F(Q)})
=\min\{
\ind_F(\alpha),
\ind_F(\alpha+\gamma)\}.
\]
\end{lemma}
\begin{proof}
    This follows by identifying the index in the Brauer group and using \cite[Thm. 1.3]{Schofieldvanderbergh}.
\end{proof}
\begin{lemma}\label{lemma:2}
    Let $F/\bb C$ a field extension and $a\in  H^2(F,\mu_2)$, $0\neq b\in H^2(\bb C(\bb P^2),\mu_2)$ forms. Then $\ind_{F(\bb P^2)} (a+b)=2\ind_F(a)$.
\end{lemma}
\begin{corollary}\label{corollary:AMpowers}
    For any $n\geq 1$ we have $\Tor(X^n)=2$ and $I_R(X^n)=R(X^n)=2^n$.
\end{corollary}
\begin{proof}
 We show the second claim by induction. The case $n=1$ is clear as $X$ admits a unirational parametrisation of degree $2$ and $\Tor(X)=2$ since $X$ does not admit a decomposition of the diagonal. For $\Tor(X^n)=2$ see Lemma \ref{lemma:torproducts}.  Moreover by Lemma \ref{lemma:Runirational} we have the upper bound $R(X^n)\leq 2^n$.
    Set $F=\bb C(X^{n-1})$ and $K_F=F(\bb P^2)$. Regarding $X^n$ as a birational conic bundle over $X^{n-1}\times \bb P^2$ we have $\bb C(X^n)=K_F(Q)$, where $Q$ is as in (\ref{eq:AM}) is the Severi-Brauer variety associated to pullback of $\beta_1+\beta_2$ to $K_F$. Set \[\alpha_n:=\sum_{j=1}^n pr_j^*f^*\beta_1\in H_{nr}^2(\bb C(X^n), \mu_2).
    \]
    We have by Lemma \ref{lemma:2} that $\ind_{K_F}(\alpha_{n-1}+f^*\beta_1)=2\ind (\alpha_{n-1})$ and we can conclude using Lemma \ref{lemma:1} that $\ind(\alpha_{n})=2^n$. The claim now follows from Proposition \ref{proposition:perodindex}.
\end{proof}
\begin{remark}\label{remark:AM}
\begin{enumerate}
\item The argument in the proof of Proposition \ref{proposition:perodindex} shows that $\ind(\alpha)\mid I_{CH_0}(X)\mid I_R(X)$. Hence Corollary \ref{corollary:AMpowers} also shows $I_{CH_0}(X^n)=2^n$.
\item    One question that arises from Corollary \ref{corollary:AMpowers} is if $I_R$ is multiplicative invariant for products of smooth projective complex varieties. We suspect that the answer is negative but we do not know any example where this does not hold.
\end{enumerate}
\end{remark}

\subsection{Using singular reference varieties}

Much of the success that the use of the decomposition of the diagonal has had in solving rationality question is obtained roughly as follows: find a singular reference variety $X$ satisfying a property $\mathfrak P$ which obstructs $\Tor=1$ for smooth proper varieties degenerating to $X$. Such a property is often having nontrivial unramified cohomology (Proposition \ref{proposition:perodindex}) or global differential forms (Proposition \ref{prop:formsTor}). Then one uses a suitable birational modification $X'$ of $X$ which together with the property $\mathfrak P$ show $\Tor(X)>1$. One particularly powerful example is the following result of Schreieder.
\begin{theorem}\cite[Thm. 8.6]{Schreiedersurvey}
      Let $m \geq 2$ be invertible in $k$ and $X$ be a $k$-variety. Assume that there exist
    integers $i \geq 1$ and $j$ and a class $\alpha \in H^i_{\mathrm{nr}}
        \bigl(k(X)/k,\mu_m^{\otimes j}\bigr)$
    of order $m$ such that for every alteration $\tau \colon X' \to X$ and every scheme point $x \in Y'$ lying over $Y^{\mathrm{sing}}$, one has
    \begin{equation}\label{eq:vanishingschreieder}
        \left(\tau^*\alpha)\right|_x= 0 \in H^i\bigl(\kappa(x),\mu_m^{\otimes j}\bigr).
    \end{equation}
    Then $m\mid \Tor(X)$.
\end{theorem}
When $\dim X=3$ and $X$ is rationally connected we can remove the vanishing condition (\ref{eq:vanishingschreieder}) by using the invariant $R$.
\begin{proposition}\label{proposition:Rthreefolds}
    Let $k$ be an algebraically closed field of characteristic zero. Let $X$ and $Y$ be integral projective threefolds which admit rationally connected projective desingularisations. Let $\pi:Y\dashrightarrow X$ be a birational morphism. Then $R(X)>1$ if and only if $R(Y)>1$.
\end{proposition}
\begin{proof}
Let $W$ be a common smooth projective resolution of $X$ and $Y$.
By Lemma \ref{lemma:Runirational}, it suffices to show that
$R(X)=1$ implies $R(W)=1$. Choose a dense open
$U\subset X$ over which $W\to X$ is an isomorphism.
Lift a chain over $k(X)$ joining $\eta_X$ to a constant point, up to
and including its first marked point outside $U$. Each such link
lifts by properness, and the lifts agree at the marked points in
$U$. If all marked points lie in $U$, the lifted chain joins
$\eta_W$ to a constant point. Otherwise it joins $\eta_W$ to a
point $e\in(W\setminus U)(k(X))$.
The closure $Z$ of the image of $e$ is dominated by $W$ and has
dimension at most two. A smooth projective model of $Z$ is thus
rational by rational connectedness and Castelnuovo's criterion.
Since $e$ factors through the generic point of $Z$, it is
$R$-equivalent in $W(k(X))$ to a constant point. Hence $R(W)=1$.
Applying the same argument to $Y$ concludes the proof.
\end{proof}
\begin{remark}\label{remark:positivechar}
    The statement of Proposition \ref{proposition:Rthreefolds} fails in positive characteristic. In fact in this case there are supersingular quartic surfaces in $\bb P^3$ which are unirational \cite{shiodaunirationality},\cite{Rudankovsupersingular}. Taking a cone over such surfaces gives a variety $X$ with $R(X)=1$ and a desingularisation $Y$ with $R(X)>1$.
\end{remark}
As a first direct consequence of Proposition \ref{proposition:Rthreefolds} we have the following.
\begin{corollary}\label{corollary:threefoldR}
     Let $k$ be an algebraically closed field of characteristic zero. Let $X$ be an integral projective threefold with rationally connected resolution and $H_{nr}^i(k(X)/k,\mu_n)\neq 0$ 
     for some $i\geq 1$, then $R(X)\geq 2$. 
\end{corollary}
\begin{proof}
    Unramified cohomology is a birational invariant for integral $k$-varieties \cite[Prop. 1.2]{CTOjanguren}, hence the claim follows by Proposition \ref{proposition:perodindex} and Proposition \ref{proposition:Rthreefolds}.
\end{proof}
\begin{remark}
   Applying Corollary \ref{corollary:threefoldR} to the Artin--Mumford threefold discussed in Section \ref{section:Period-index} offers a very short proof of the fact that a very general quartic double solid or quartic threefold is not stably rational. This has been first proven by Voisin \cite{VoisinInventiones} and Colliot-Thélène--Pirutka \cite{CTP2016} respectively. In both papers a careful analysis of the singularities of the reference variety and their desingularisation is necessary. On the other hand, the conic bundle described in (\ref{eq:AM}) clearly has a birational model as a quartic double solid $X_1$ and hence as a quartic threefold $X_2$, as well as having nontrivial $H^2_{\mathrm{nr}}(k(X)/k, \mu_2)$. Corollary \ref{corollary:threefoldR} implies that $R(X_1)=R(X_2)=2$ and specialisation in form of Proposition \ref{proposition:specialisation} concludes the argument.
\end{remark}
\begin{remark}\label{remark:dim3}
  The statement of Corollary \ref{corollary:threefoldR} does not hold in dimension $2$ and $\geq4$. In fact in the first case one takes a cone over an elliptic curve (which has nontrivial unramified cohomology \cite[Introduction]{CTsurvey95}) and in the second one takes iterated cones over the Artin-Mumford threefold. In both cases one obtains varieties which has nontrivial unramified cohomology and have $R=1$.
\end{remark}
\begin{theorem}\label{theorem:lessvanishing}
Let $k$ be an algebraically closed field, let $X$ be a proper $k$-variety. Let $\tau\colon X'\to X$ be a projective resolution
which is an isomorphism over a nonempty smooth open
subset $U\subseteq X$. Set $E=X'\setminus\tau^{-1}(U)$. Let $S$ be either $\Spec k$ or a non-uniruled projective $k$-variety. Let $p:U\to S$ be a dominant morphims that extends to a morphism $p': X'\to S$ with
with smooth generic fibre.
Suppose that there exists a nonempty family of
nonzero classes
\begin{equation}\label{eq:lessvanishing}
0\neq \alpha_i\in H^{q_i}_{\mathrm{nr}}
    (k(X)/k(S),\mu_{n_i}^{\otimes j_i}),\,\,\,\, i\in I,
\end{equation}
where $q_i>0$ and $n_i\geq 2$ is invertible in $k$,
such that for every $e\in E_{k(S)}(k(X))$ there exists an
$i\in I$ with $\alpha_i(e)=0$. Then $R(X)\geq 2$.
\end{theorem}
\begin{proof}
Suppose $R(X)=1$ and choose a chain of rational curves over
$k(X)$ joining $\eta_X$ to a $k$-point of $X$. By properness
of $\tau$, each curve whose starting point lies in $U$ lifts
to $X'$, and the lifts agree at the points in $U$ where
consecutive curves meet. Each lifted curve lies over the generic point of $S$. Indeed,
a curve starting over the generic point and projecting
nonconstantly to $S$ would spread out to a dominating family
of rational curves on $S$, contrary to non-uniruledness.
Since evaluation of each $\alpha_i$ is constant along rational
curves in the generic fibre (\cite[\S 5]{Schreiedersurvey} and the argument of Proposition \ref{proposition:perodindex}), its
value at the endpoint of the first lifted curve is
$\alpha_i\ne0$. By hypothesis this endpoint does not lie in
$E$. Repeating the argument for the remaining curves gives
a chain in $X'$ ending at a $k$-point of $U$ over the generic
point of $S$. Thus $S=\Spec k$, and every $\alpha_i$ vanishes
at this point giving a contradiction.
    
\end{proof}
\begin{remark}\label{remark:compoenentsincriterium}
\begin{enumerate}
    \item If the variety $X$ is an integral component of a proper $k$-scheme $\cal X$ and the open $U\subset X$ does not meet the other irreducible components of $\cal X$, then the proof of Theorem \ref{theorem:lessvanishing} shows that $\eta_X\not\sim_R z_{k(X)}$ in $\cal X(k(X))$ for any $z\in X(k)$.
    \item Given a map $U\to S$ as in Theorem \ref{theorem:lessvanishing} one can always find a resolution $X'\to X$ which extends to $X'\to S$ and has smooth generic fiber over $S$.
    \end{enumerate}
\end{remark}

\begin{corollary}\label{corollary:fourfoldsR}
    If in the setting of Theorem \ref{theorem:lessvanishing} we additionally assume that $X'$ is rationally connected and that at least one of the following condition hold:
    \begin{enumerate}
        \item $\dim (X')\leq 4$ and $\mathrm{char} k=0$;
        \item $\dim (X')\leq 3$ and $\mathrm{char} k\geq 0$.
    \end{enumerate}
    Then to obtain the conclusion $R(X)\geq 2$ we only need to show condition (\ref{eq:lessvanishing}) for points $e\in E$ that lie in the rationally connected components of $E$.
\end{corollary}
\begin{proof}
Let $e\in E(k(X))$ and let $Z$ be the closure
of its image. Since $Z$ is dominated by $X'$, it is
rationally connected. If $Z$ is an irreducible component of $E$, the required
vanishing follows from the hypothesis. Otherwise
$\dim Z\leq2$ in case (i) and $\dim Z\leq1$ in case (ii).
In either case $Z$ is rational. Since $e$ lies over the generic point of $Z$, it follows
that $e$ is $R$-equivalent in $X'$ to a constant point.
Consequently all the $\alpha_i$ vanish at $e$.
The assertion follows from Theorem \ref{theorem:lessvanishing}.   
\end{proof}

\begin{remark}
    Using similar examples as in Remark \ref{remark:dim3} and \ref{remark:positivechar} one can see that the conditions (i) and (ii) of Corollary \ref{corollary:fourfoldsR} cannot be weakened.
\end{remark}

\section{Torsion order of fibrations}\label{section:Torsion orders of fibrations}
In this section let $k$ be an arbitrary field. In this section we investigate how a fibartion structure $X\to B$ reflects on the invariants $\Tor(X),I_R(X)$ and $R(X)$ of Section \ref{section:preliminaries}.
\subsection{Torsion order of fibrations}
\begin{proposition}\label{lemma:divisibility}
    Let $X\to B$ be a dominant morphism 
    of proper
    $k$-varieties with $B$ smooth.
    Denote by $\eta_B\in B$ the generic point and consider the generic fiber $X_{\eta_B}$ as a $k(B)$-variety. If $\Tor(X)<\infty$, then \begin{equation}\label{eq:0}
    \Tor(X)\;|\;\Tor(B)\Tor(X_{\eta_B}).
    \end{equation}
    In particular, for an integer $e\in \bb Z$ with $e A_0((X_{\eta_B})_L)=0$ for all field extension $L/k(B)$, it follows that $\Tor (X)|\Tor(B)\mathrm{ind}(X_{\eta_B})e$, where $\mathrm{ind}(X_{\eta_B})=\gcd_{x\in CH_0(X_{\eta_B})} \deg(x)$.
\end{proposition}
\begin{proof}
Denote $K=k(B)$, $Q=X_{\eta_B}$ and let $\delta_Q$ be the $K(Q)$-point of the $K$-variety $Q$ given by restricting the diagonal.
    By the definition 
    of $\Tor(Q)$,
    there exits a zero cycle $z\in CH_0(Q)$ such that $$z_{K(Q)}=\Tor (Q)\delta_Q\in CH_0(Q_{K(Q}).$$  
    Choose a zero-cycle representing \(z\) and push it forward along the closed immersion \(Q\hookrightarrow X\times_k\operatorname{Spec}K\). Taking its closure in \(X\times_k B\) gives a cycle \(Z\in CH_{\dim B}(X\times_k B)\).
    This is a correspondence and as we assumed $B$ to be smooth for every field extension $L/k$ the base change correspondence $Z_L$ induces a morphism \begin{equation*}
    {Z_{L}}_*:CH_0(B\times_k L)\to CH_0(X\times _kL).
     \end{equation*}
For $L=K(Q)$, by construction we have 
\begin{equation}\label{eq:1}
{Z_{K(Q)}}_*\delta_B=z_{K(Q)}=\Tor(Q)\delta_Q=\Tor(Q)\delta_X.
\end{equation}
where $\delta_B$ now denotes its base change to $K(Q)$,
and cycles on $Q_{K(Q)}$ are understood via their
pushforward to $X_{K(Q)}$.
On the other hand we also have
\begin{equation}\label{eq:2}
{Z_{K(Q)}}_* \Tor(B)\delta_B={Z_{K(Q)}}_*w_{K(Q)}
\end{equation}
for some zero cycle $w\in CH_0(B)$. Equating $\Tor(B)$ times equation (\ref{eq:1}) and (\ref{eq:2}) together we obtain \[
\Tor(B) \Tor(Q)\delta_X={Z_{{K(Q)}}}_*w_{K(Q)}=(Z_{*}w)_{K(Q)}
\]
which shows the claim (\ref{eq:0}). For the second claim let $x\in CH_0(Q)$ be a zero cycle of degree $\mathrm{ind}(Q)$. Then $\deg(\mathrm{ind}(Q)\delta_Q-x_{K(Q)})=0$, hence by assumption we conclude $e\cdot \mathrm{ind}(Q)\delta_{Q}=e\cdot x_{K(Q)}$ in $CH_0(Q_{K(Q)})$.
\end{proof}
\begin{remark}
We note that the claim of Proposition \ref{lemma:divisibility} can fail when the base variety $B$ is singular. For example take a smooth projective variety $Y\subset \bb P^n$ with finite nontrivial torsion order and set $B\subset \bb P^{n+1}$ to be the cone over $Y$ and denote $z\in B$ the vertex. Then the blow up $\Bl_v B\to B$ gives a fibration with $\Tor(Y)=\Tor(\Bl_v B)>1$ which is incompatible with the claim of Proposition \ref{lemma:divisibility}.
   
\end{remark}
\begin{corollary}\label{corollary_dod_field_extension}
    Let the notation be as in Proposition \ref{lemma:divisibility}. If there exists a finite field extension $L/k(B)$ such that the base change $(X_{\eta_B})_L$ admits a decomposition of the diagonal (e.g. $(X_{\eta_B})_L$ is rational) then $\Tor (X)|\Tor(B)[L:K]$.
\end{corollary}
\begin{proof}
   By \cite[Lem. 1.3(4)]{ChatzistamatiouLevine},
   $$\Tor(X_{\eta_B})\mid [L:K]\Tor((X_{\eta_B})_L)$$
   Combined with Proposition \ref{lemma:divisibility}, this implies the claim.
\end{proof}
\begin{example}(Quadric bundles)\label{example:quadricbundles}
Lemma \ref{lemma:divisibility} directly implies that a smooth quadric fibration $X$ over a smooth rational base $B$ has $\Tor(X)\in \{1,2\}$ depending if $X$ admits a decomposition of the diagonal or not. In fact the index a of a smooth quadric is one or two \cite[Cor. 71.3]{Karpenkoquadrics} and the degree map is injective \cite[Cor. 71.4]{Karpenkoquadrics}. Alternatively note that a smooth quadric $X_{k(B)}$ always contains a closed point $p\in X_{k(B)}$ of degree at most two and base change to its residue field makes $X_{k(B)}$ rational, so the claim follows from Corollary \ref{corollary_dod_field_extension}.
\end{example}
\begin{lemma}\label{lemma:torproducts}
     Let $X$ and $Y$ be smooth proper geometrically integral
$k$-varieties admitting zero-cycles of degree one. Then \[
    \Tor(A\times B)=\mathrm{lcm}(\Tor(A),\Tor(B)).
    \]
\end{lemma}
\begin{proof}
    Choose zero-cycles $x$ and $y$ of degree one on $X$ and
$Y$, respectively. Exterior product with $y$ and projection
onto $X$ exhibit $A_0(X_L)$ as a direct summand of
$A_0((X\times Y)_L)$ for every extension $L/k$.
The same holds for $Y$. Hence
\[
\mathrm{lcm}(\Tor(X),\Tor(Y))\mid\Tor(X\times Y)
\]
by Lemma \ref{lemma:tormeasures}, applied to the differences
of the generic and degree one cycles.
Conversely, let $m$ be a common multiple of $\Tor(X)$ and
$\Tor(Y)$ and put $F=k(X\times Y)$. Over $F$ we have
\[
[\delta_{X\times Y}]-x\times y
=([\delta_X]-x)\times[\delta_Y]
+x\times([\delta_Y]-y).
\]
Both terms on the right are annihilated by $m$ by
Lemma \ref{lemma:tormeasures}. Thus $\Tor(X\times Y)\mid m$,
as desired.
\end{proof}
\begin{remark}
    In \cite[Lem. 11.3]{Schreiedersurvey} Schreieder shows that if $X=A\times B$ is a product of proper varieties then $\Tor(X)\mid \Tor(A)\Tor(B)$. As $\Tor(A_{k(B)})\mid \Tor (A)$ the statement of Proposition \ref{lemma:divisibility} refines loc. cit. when $A$ or $B$ is smooth. 
\end{remark}

\section{Torsion order of quotients}\label{section_torsion_order_of_quotients}
\subsection{The nonabelian case: the method of “enough automorphisms”}
The method of “enough automorphisms” is a technique introduced by Inose--Mizukami \cite{InoseMizukami} to prove that for a smooth surface $S$ and a suitable subgroup of the automorphims group $H\subset \Aut(S)$ the quotient $S/H$ has trivial group of zero cycles, i.e. the degree map $\deg:CH_0(S/H)\xrightarrow{\cong} \bb Z$ is an isomorphism, and in particular satisfies Bloch's conjecture. The method has been further refined by Barlow \cite{Barlowsurfaces}. We recall the method and show that it can give information about the torsion order.

Let $G$ be a finite group, $A$ a commutative ring and $A[G]$ the group ring consisting of finite sums $\sum_{g\in G}a_gg$ where $a_g\in A$. 
\begin{definition}
    For a subgroup $H\subset G$, its group norm is the element $N(H)=\sum_{h\in H}h\in A[G]$. 
    For subgroups $G_1,\dots,G_n\subset G$, we will denote $\cal I(H_1,\dots,H_n)$ the two-sided ideal of $A[G]$ generated by the norms $N(H_1),\dots,N(H_n)$. If $G$ is the automorphism group of a $k$-variety and we want to consider the induced morphism on Chow groups, we will by abuse of notation write $N(H)=\sum_{h\in H}h_*$. This will be clear from the context.
\end{definition}
We recall the following lemma from \cite[Lem. 2.2]{Barlowsurfaces} and \cite[Lem. 2]{InoseMizukami} to motivate Lemma \ref{lemma:torenough}.
\begin{lemma}\label{lemma:blochenough}
    Let $A=\bb C$. Let $S$ be a smooth complex variety and $G\subset \Aut(S)$ a finite subgroup with $H,H_1,...,H_n\subset G$ subgroups such that the following conditions hold:
    \begin{enumerate}
        \item $N(H)\in \cal I(H_1,\dots,H_n)$
        \item each quotient $S/H_i$ satisfies $\ker (\deg:CH_0(S_i)\to \bb Z)=0$.
    \end{enumerate}
    Then also $\ker(\deg:CH_0(S/H)\to \bb Z)=0$.
\end{lemma}

We remark that the previous lemma is in both sources formulated for surfaces, but the proof works in arbitrary dimension.

In the following we adapt Lemma \ref{lemma:blochenough} to a statement about the torsion order. 
Throughout the rest of the section we make the following assumptions: 
\begin{enumerate}
    \item[$\bullet$] $k$ is a field of characteristic zero
    \item[$\bullet$] $X$ is a smooth projective $k$-variety,
    \item[$\bullet$] $G\subset \Aut_k(X)$ is a finite subgroup,
    \item[$\bullet$] $A$ is a commutative ring.
\end{enumerate}
  Furthermore, we let the elements of the group ring $A[G]$ act on $CH_i(X_L,A)$ for any field extension $L/k$ by pushforward. 

\begin{notation}
We denote by $X_G$ a smooth projective model of the quotient $X/G$.   
\end{notation}
The induced rational map $q:X\dashrightarrow X_G$ can be resolved using a resolution $\tilde X$ of the graph of $q$:
\[\begin{tikzcd}
	& {\tilde X} & \\
	X && {X_G}
	\arrow["\rho"', from=1-2, to=2-1]
	\arrow["{q'}", from=1-2, to=2-3]
	\arrow["q", dashed, from=2-1, to=2-3]
\end{tikzcd}
\]
Hence, using \cite[Ex. 16.1.11]{Fulton1998},
we get pullback and pushforward maps on zero cycles
\begin{equation}\label{eq:pullpushquotient}
    q_*:CH_0(X_L,A)\to CH_0(({X_G})_L,A)\,\,\,\text{and}\,\,\,q^*:CH_0(({X_G})_L,A)\to CH_0((X_L,A).
\end{equation}
Note that $q^*$ is defined using Gysin pullback \cite[Def. 8.1.2]{Fulton1998} as $\tilde X$ and $X_G$ are both smooth. Moreover, as $q_*,q^*$ both maps preserve
the subgroups of degree zero and induce 
\begin{equation}\label{eq:pullpushquotient1}
    q_*:A_0(X_L,A)\to A_0(({X_G})_L,A)\,\,\,\text{and}\,\,\,q^*:A_0(({X_G})_L,A)\to A_0((X_L,A).
\end{equation}
\begin{lemma}\label{lemma:pullpush}
    For every field extension $L/k$ 
    the composition of the maps in (\ref{eq:pullpushquotient}) and (\ref{eq:pullpushquotient1}) satisfy \[q_*q^*=|G|id_{X_G}\,\,\,\text{and}\,\,\,q^*q_*=\sum_{g\in G}g_*.\]
    In particular if $|G|$ is invertible in $A$, then $q^*$ induces an isomorphism between $CH_0(({X_G})_L,A)$ and $\frac{N(G)}{|G|}CH_0(X_L,A)$. 
\end{lemma}
\begin{proof}
    For the first assertion see \cite[Lem. 1]{InoseMizukami}. The second assertion follows immediately from this.
\end{proof}

\begin{lemma}\label{lemma:torenough}
    Let $X$ be a smooth projective variety over $k$, $A$ be a commutative ring and $d_1,\dots,d_n\geq 1$ integers. Let $G\subset \Aut_k(X)$ be a finite subgroup and $H,H_1,\dots,H_n\subset G$ subgroups such that the following conditions hold:
    \begin{enumerate}
        \item $N(H)\in \cal I(d_1H_1,\dots,d_nH_n)$, and
        \item each quotient $X/H_i$ has a smooth projective model $X_{H_i}$ with $\Tor^A(X_{H_i})\mid d_i$.
    \end{enumerate}
    Let $h=|H|$. Then for a smooth projective model $X_H$ of the quotient $X/H$ we have $$\Tor^A(X_H)\;|\;h^2.$$ Furthermore, if $h\in A^\times$, then $\Tor^A(X_H)=1$ whever $X_H$ contains a zero cycle of degree one.
\end{lemma}
\begin{proof}
For any field extension $L/k$ and smooth variety $Z$ we have
\begin{equation}\label{eqn_d_annihilates_M}
\Tor^A(Z)\;|\; d\Rightarrow d A_0(Z_L,A)=0    
\end{equation}
which follows from Lemma \ref{lemma:tormeasures}. For each $i$ the rational map
$q_i:X\to X/H_i\dashrightarrow X_{H_i}$
induces by Lemma \ref{lemma:pullpush} a morphism
$$q_{i*}:A_0(X_L,A)\to A_0({X_i}_L,A)$$
and a pullback $q_i^*$ such that $q_i^*q_{i*}= N(H_i)$.
Then for all elements $\alpha\in A_0(X_L,A)$ we have
$$d_iN(H_i)(\alpha)=q_i^*(d_iq_{i*}(\alpha))\stackrel{(\ref{eqn_d_annihilates_M})}{=}0$$
and therefore assumption $(i)$ implies that $N(H)$ acts as the zero-action on $A_0(X_L,A)$. In particular, again by Lemma \ref{lemma:pullpush}, denoting $q:X\dashrightarrow X_H$, we get that $q^*q_*=N(H)$ and $h=q_*q^*$
and therefore on $A_0(X_L,A)$ we have the identity of operations
$$h^2 \mathrm{id}=q_*(q^*q_*)q^*=q_*(N(H))q^*=0.$$
Let $L=k(X)$. Then by definition 
this implies that $\Tor^A(X_H)\;|\;h^2.$ Furthermore, if $h\in A^\times,$ then $\mathrm{id}=0$ on $A_0({X_H}_L,A)$ which implies that $\Tor^A(X_H)=1$.
\end{proof}

\subsection{The abelian case: character operations on Chow groups}

In this section we introduce a further method to prove that a variety $X$ has $\Tor(X)=1$. The method is again based on an analysis of the torsion order of quotients of $X$ by subgroups of a group $G$ but this time we assume that $G$ is abelian. The main result is Proposition \ref{prop:charactercrit}. A few remarks are in order: 
Lemma \ref{lemma:torenough} is sufficient to construct smooth complex hypersurfaces of arbitrary degree with a decomposition of the diagonal, but in order to prove Theorem \ref{theoremmain} we need Proposition \ref{prop:charactercrit}. $G$ being abelian allows for a finer criterion in terms of characters. We will give an interpretation of this coming from motives in Remark \ref{remark_motives} and the results of this section are probably well-known to the expert but we include them for the sake of completeness and clarity. Finally, Proposition \ref{prop:charactercrit} is not an immediate consequence of Lemma \ref{lemma:torenough} but the latter sometimes allows to verify the assumptions of the former.

In this section we fix the following setting: Let $X$ be a smooth projective $k$-variety with autormorphism group $\Aut(X)$ and assume that 
\begin{enumerate}
    \item[$\bullet$] $G\subset \Aut(X)$ is a finite abelian subgroup,
\item[$\bullet$]  $A\subset \bb C$ is a subring, and 
\item[$\bullet$] $A$ contains $1/|G|$ and all roots of unity that occur as values of characters $\chi:G\to \bb C^*$. 
\end{enumerate}

Associated to a character $\chi:G\to \bb C^*$ we define an averaging operator 
\[
e_{\chi}:=\frac{1}{|G|}\sum _{g\in G}\chi(g)^{-1}g_*.
\]
Recall that for a subgroup $H\subset G$ we defined
$$N(H)=\sum_{h\in H}h_* \text{ and } e_H=\frac{N(H)}{|H|}.$$
These define morphisms
$$e_\chi, N(H),e_H:\CH_0(X,A)\to \CH_0(X,A)$$
induced by extending the map $g_*([x])=[g(x)]$ linearly. Being sums of proper push-forwards, these morphisms restrict to the subgroup $A_0(X,A)$.

\begin{lemma}\label{lemma_averaging_operators}
    The averaging operators satisfy the following properties:
    \begin{enumerate}
     \item (Eigenvalue identity.)   For all $g\in G$ we have $g_*e_\chi=\chi(g)e_\chi$.
        \item $
    e_\chi\cdot e_{\chi'}=\delta_{\chi,\chi'}e_{\chi}$, where $\delta$ is the Kronecker symbol.
    \item  
    $e_He_\chi=\begin{cases}
        e_\chi\,\,\,\,&\text{if}\,\,\chi|_H=1,\\
        0\,\,\,\,&\text{if}\,\,\chi|_H\neq 1.    
    \end{cases}$
        \item  Let $\widehat G$ denote the group of all characters of $G$. Then $\sum_{\chi\in\widehat G}e_\chi=\operatorname{id}_{\CH_0(X,A)}$. Furthermore, for any subgroup $H\subset G$ the sum $\sum _{\chi|_H=1}e_\chi=\frac{N(H)}{|H|}=e_H$.

 \item  For every subgroup $H\subset G$, the operators $e_H$ are idempotent, i.e. $e_H^2=e_H$, and there is a sequence of isomorphisms
\[
\mathrm{CH}_0((X_H)_L,A)
\xrightarrow[\cong]{q_H^*}
e_H\mathrm{CH}_0(X_L,A)
\xrightarrow{\cong}
\bigoplus_{\substack{\chi\in\widehat G\\ \chi|_H=1}}
e_\chi\mathrm{CH}_0(X_L,A).
\] 
        \end{enumerate}
\end{lemma}
\begin{proof}
(i) We first prove the eigenvalue identity which will then imply the rest step by step.
\[
\begin{aligned}
g_*e_\chi
&=\frac{1}{|G|}\sum_{t\in G}\chi(t)^{-1}(gt)_*\\
&=\frac{1}{|G|}\sum_{t\in G}\chi(g^{-1}t)^{-1}t_*\\
&=\chi(g)e_\chi.
\end{aligned}
\]

(ii) This follows from the following equalities, in which the second follows from (i): \[
\begin{aligned}
e_\chi e_{\chi'}
&=\frac{1}{|G|}\sum_{g\in G}\chi(g)^{-1}g_*e_{\chi'}\\
&=\left(\frac{1}{|G|}\sum_{g\in G}
    \chi(g)^{-1}\chi'(g)\right)e_{\chi'}\\
&=\delta_{\chi,\chi'}e_{\chi'}.
\end{aligned}
\]
The last equality is the orthogonality relation for one-dimensional characters. Indeed, for $\chi=\chi'$ this is clear. For $\chi\neq\chi'$ one notes that $\sum_{g\in G}
    \chi^{-1}\chi'(g)=\sum_{g\in G}
    \chi^{-1}\chi'(hg)$ and $(\chi^{-1}\chi'(h)-1)\neq 0$ for some $h\in G$ and therefore $\sum_{g\in G}
    \chi^{-1}\chi'(g)=0$.

(iii) By definition and the eigenvalue identity,
\[
e_He_\chi
=\frac{1}{|H|}\sum_{h\in H}h_*e_\chi
\stackrel{(i)}{=}\left(\frac{1}{|H|}\sum_{h\in H}\chi(h)\right)e_\chi.
\]
If $\chi|_H=1$, the average is $1$. Otherwise, since, by the same argument as in (ii), the sum of a nontrivial character indexed over \(H\) is zero, it is zero. 

(iv) 
Expanding the definition gives
\[
\sum_{\chi\in\widehat G}e_\chi
=
\frac{1}{|G|}\sum_{g\in G}
\left(\sum_{\chi\in\widehat G}\chi(g)^{-1}\right)g_*.
\]
The inner sum satisfies
\[
\sum_{\chi\in\widehat G}\chi(g)^{-1}
=
\begin{cases}
|G|,&\text{if }g=1,\\
0,&\text{if }g\ne1.
\end{cases}
\]
Indeed, $|\widehat G|=|G|$, and for $g\ne1$ there is a
character $\psi$ with $\psi(g)\ne1$. Reindexing the sum by
$\chi\mapsto\chi\psi$ shows that it equals itself multiplied
by $\psi(g)^{-1}$, hence is zero.

Only $g=1$ therefore survives, yielding
\[
\sum_{\chi\in\widehat G}e_\chi=\operatorname{id}_{\CH_0(X,A)}.
\]
Multiplying this identity by $e_H$ and using (iii), we obtain
\[
e_H
=e_H\sum_{\chi\in\widehat G}e_\chi
=\sum_{\substack{\chi\in\widehat G\\ \chi|_H=1}}e_\chi.
\]

    (v) 
    For the first assertion note that 
    \[
e_H^2
=\frac1{|H|^2}\sum_{h,h'\in H}(hh')_*
=\frac1{|H|^2}\sum_{u\in H}|H|\,u_*
=e_H.
\]
We turn to the second assertion. The first isomorphism follows from
\[
(q_H)_*q_H^*=|H|\operatorname{id},
\qquad
q_H^*(q_H)_*=|H|e_H,
\]
which holds by Lemma \ref{lemma:pullpush}, since $|H|$ is invertible in $A$; its inverse is
$|H|^{-1}(q_H)_*$.
The second isomorphism and its inverse are given by
\[
z\longmapsto(e_\chi z)_{\chi|_H=1},
\qquad
(z_\chi)_{\chi|_H=1}\longmapsto
\sum_{\chi|_H=1}z_\chi.
\]
These maps are mutually inverse because $e_H$ is idempotent and by (ii) and (iv) we have that
$e_H=\sum_{\chi|_H=1}e_\chi$ and $e_\chi e_\psi=\delta_{\chi,\psi}e_\chi.$
\end{proof}

\begin{proposition}\label{prop:charactercrit}
Let $X$ be a proper smooth $k$-variety and $G\subset \Aut(X)$ a finite abelian group. Let $H\subset G$ be a subgroup and $X_G, X_H$ be smooth projective models of the quotients $X/G, X/H$. Assume that
\begin{enumerate}
    \item $\Tor^A(X_G)\mid d$ and 
    \item $de_{\chi}A_0(X_L,A)=0$ for every field extension $L/k$ and every nontrivial character such that $\chi|_H=1$.
\end{enumerate}
Then $\Tor^A(X_H)\mid d$ for $X_H$ containing a degree one zero cycle.
\end{proposition}
\begin{proof}
We are going to show that $dA_0((X_H)_L,A)=0$ for all field extensions $L/k$. This implies the statement. We first recall that by Lemma \ref{lemma_averaging_operators}(v) for every subgroup $H\subset G$ there is an isomorphism
$$A_0((X_H)_L,A)\xto{\cong}e_HA_0(X_L,A)$$
and the group on the right can be identified as follows: 
$$e_HA_0(X_L,A)\cong e_1A_0(X_L,A)\oplus \bigoplus_{\chi\neq 1,\chi|_H=1} e_\chi A_0(X_L,A).$$
Indeed, the statements of the lemma restrict to $A_0$.
By assumption (ii), the direct sum on the right is annihilated by $d$. It therefore remains to show that $de_1A_0(X_L,A)=0$. But this follows again from the isomorphism
$$A_0((X_G)_L,A)\xto{\cong}e_GA_0(X_L,A)=e_1A_0(X_L,A)$$
and since by assumption (i) $d A_0((X_G)_L,A)=0$.
\end{proof}
\begin{remark}\label{remark_motives}
  For the following discussion see for example \cite{PedriniWeibel}.  If $X/H$ is smooth, then the sequence of isomorphisms in Proposition \ref{prop:charactercrit}(v) can be obtained in a motivic way. Let $m=|H|$ and 
    \[
p_H=\frac1m\sum_{h\in H}[\Gamma_h]
\in\mathrm{CH}^{\dim X}(X\times X;A).
\]
Here \(\Gamma_h\) is the graph of \(h:X\to X\). Its action on zero-cycles is
\[
(p_H)_*=\frac1m\sum_{h\in H}h_*=e_H.
\]
Since $
[\Gamma_h]\circ[\Gamma_k]=[\Gamma_{hk}]$
we get that
\[
\begin{aligned}
p_H\circ p_H
&=\frac1{m^2}\sum_{h,k\in H}[\Gamma_{hk}]\\
&=\frac1{m^2}\sum_{g\in H}m[\Gamma_g]\\
&=p_H,
\end{aligned}
\]
i.e. $p_H$ is idempotent. Since idempotents define direct summands in the category of Chow motives, we get a decomposition 
$$h(X)\cong (X,p_H)\oplus (A,\Delta-p_H)$$
Let \(q_H:X\to Z\) be the quotient map. Then
$
q_H^*(q_H)_*=m\,p_H$ and 
$(q_H)_*q_H^*=m\,\operatorname{id}_{h(Z)}
$
and hence
\[
h(Z)\xrightarrow[\sim]{q_H^*}(X,p_H),
\qquad
(q_H^*)^{-1}=\frac1m(q_H)_*.
\]
Applying the functor \(\mathrm{CH}_0\), and taking the base change to \(L\), we get the first isomorphism:
\[
\mathrm{CH}_0(Z_L;A)
\xrightarrow[\sim]{q_H^*}
e_H\mathrm{CH}_0(X_L;A).
\]

Define the character correspondences
\[
\pi_\chi=\frac1{|G|}
\sum_{g\in G}\chi(g)^{-1}[\Gamma_g].
\]
Their actions are the operators \(a_\chi\), and since $G$ is abelian (and in particular every irreducible representation of an abelian group is one-dimensional)
\[
p_H=\sum_{\chi|_H=1}\pi_\chi.
\]
Since these projectors are pairwise orthogonal,
\[
(X,p_H)\cong
\bigoplus_{\chi|_H=1}(X,\pi_\chi).
\]
Applying the functor \(\mathrm{CH}_0\) gives the second
\[
e_H\mathrm{CH}_0(X_L;A)
\cong
\bigoplus_{\chi|_H=1}a_\chi\mathrm{CH}_0(X_L;A).
\]
The same strategy works also if $X/H$ is singular if we work with birational motives due to Kahn--Sujatha \cite{KahnSujatha}. Their theory deals with the additional Lefschetz motives appearing in a desingularisation of $X/H$. This phenomenon does not appear in our approach using Chow groups because of Chow's moving lemma. We have stuck to this approach since it is closer in spirit to our applications and for the reader to get a feel for it.
\end{remark}

\begin{lemma}\label{lemma_character_rational_quotients}
    Let the notation be as in Proposition \ref{prop:charactercrit}. If $X_H$ is rational, $\chi\neq 1$ and $\chi|_H=1$, then $$e_\chi\CH_0((X\times T)_L,A)=0.$$
\end{lemma}
\begin{proof} 
Let $z:=e_\chi w \in e_\chi\CH_0((X\times T)_L,A)$ for some $w \in \CH_0((X\times T)_L,A)$ and consider the commutative diagram
    $$\xymatrix{
e_\chi\CH_0((X\times T)_L,A) \ar[dr]_{\mathrm{pr}_T} \ar[r]^{(q\times\mathrm{id})_*} & e_\chi\CH_0((X_H\times T)_L,A)\ar[d]^{\mathrm{pr}_T}_\cong\\
 & e_\chi\CH_0(T_L,A)}.$$
 The projection on the right is an isomorphism since $X_H$ is rational and therefore universally $\CH_0$-trivial. Furthermore, $\mathrm{pr}_T(z=\frac{1}{|G|}\sum _{g\in G}\chi(g)^{-1}g(w))=0 $ since $\mathrm{pr}_T(g(w))=\mathrm{pr}_T(g'(w))$ for all $g,g'\in G$ and $\sum _{g\in G}\chi(g)^{-1}=0$ since $\chi\neq 1$. Indeed, let $g'$ be an element such that $\chi(g')\neq 1$, then this follows from the identity $(1-\chi(g')^{-1})\sum_{g\in G}\chi(g)^{-1}=0$. Therefore $(q\times\mathrm{id})_*(z)=0$ and $$|H|z=N(H)z=(q\times\mathrm{id})^*(q\times\mathrm{id})_*(z)=0.$$ The equality $|H|z=N(H)z$ follows from the assumption that $\chi|_H=1$ and the fact that $h_*e_\chi=\chi(h)e_\chi$ by Lemma \ref{lemma_averaging_operators}(iv). Since $|H|\in A^\times,$ we get that $z=0$.
\end{proof}

\begin{lemma}\label{lemma:characterretsriction}
Let $H\subset G$ be a subgroup and $\chi:G\to \bb C^\times$ a character with $\chi|_{H}=1$. Let $\bar \chi:G/H\to \bb C^\times$ be the induced character.
    Let $X_H$ be a smooth proper model of $X/H$ and assume $|H|\in A^*$. Then there is a isomorphism of $A$-modules 
    \[
    e_\chi A_0(X_L,A) \cong e_{\bar \chi}A_0((X_H)_L,A)
    \]
    for all field extensions $L/k$.
\end{lemma}
\begin{proof}
    For the projection $q:X\dashrightarrow X_H$ we have $e_\chi q^*=q^*e_{\bar \chi}$ and $e_{\bar \chi}q_*=q_*e_{\chi}$, 
i.e. the diagram
\[
\begin{tikzcd}[column sep=large]
\mathrm{CH}_0((X_H)_L;A)
  \arrow[r, "q^*"]
  \arrow[d, "e_{\bar\chi}"']
&
\mathrm{CH}_0(X_L;A)
  \arrow[d, "e_\chi"]
\\
\mathrm{CH}_0((X_H)_L;A)
  \arrow[r, "q^*"']
&
\mathrm{CH}_0(X_L;A)
\end{tikzcd}
\]
commutes. By Lemma \ref{lemma_averaging_operators}$(v)$
there is an isomorphism
\[
q^*:\mathrm{CH}_0((X_H)_L;A)
\xrightarrow{\sim}
e_H\mathrm{CH}_0(X_L;A).
\]
Moreover, \(\chi\) is trivial on \(H\), and therefore by Lemma \ref{lemma_averaging_operators}$(iii)$
\[
e_He_\chi=e_\chi.
\]
 Therefore $q^*$ restrict to an isomorphism
\[
q^*:e_{\bar \chi}\mathrm{CH}_0((_H)_L;A)
\xrightarrow{\sim}
e_\beta\mathrm{CH}_0(X_L;A).
\]
Since \(T\) is proper, these maps restrict to the desired isomorphism
\[
 q^*:e_{\bar \chi}A_0((X_H)_L,A)\xrightarrow{\sim} e_\chi A_0(X_L,A).
\]
\end{proof}

\section{Frobenius incidence varieties}\label{section_Frob_incidence_var}
\subsection{Definition and basic properties}
 We recall a variant of Frobenius incidence varieties as defined by Shimada in \cite{ShimadaFrobIncidence}. Shimada introduces the varieties $X_{r,s}$ in \cite[Ex. 1.2]{ShimadaFrobIncidence} over a field of positive characteristic $p$ and for positive integers $r,s$ which are powers of $p$. In this case $X_{r,s}$ parametrizes pairs $(x,H_y)$ of points and hyperplanes in $\bb P^n$ such that $x^s\in H_y$ and $x\in H_{y^r}$. We will not make use of the results of Shimada but use these varieties to construct our main counterexample. Furthermore, we will make less restrictions on $r,s$ and $k$.
\begin{definition}\label{definition_frob_incidence_var}
Let $k$ be a field. Denote by $x_0,\dots,x_n$ and $y_0,\dots,y_n$ the factor coordinates of the product $\bb P^n_k\times \bb P^n_k$.
    For positive integers $r,s$ with $rs>1$, the Frobenius
incidence variety $X_{r,s}$ is the complete intersection
of bidegree type $(1,s),(r,1)$ in
$\bb P^n_k\times\bb P^n_k$ defined by \begin{align*}
    \left\{
    \begin{aligned}
        F_1 &= \sum_{i=0}^{n} x_i y_i^s = 0, \\
        F_2 &= \sum_{i=0}^{n} y_i x_i^r = 0
    \end{aligned}
    \right\}.
    \end{align*}
\end{definition}

\begin{lemma} 
   Let $k$ be a field of characteristic $p>0$. If $p|s$ or $p|r$, then the varieties $X_{r,s}$ are smooth $2n-2$-dimensional $k$-varieties. In chararteristic zero $X_{r,s}$ is smooth if $sr>1$.
\end{lemma}\label{lemma_Frob_var_smooth}
\begin{proof}
This is shown in \cite[Prop. 1.1]{ShimadaFrobIncidence} for $r,s$ positive powers of $p$. The same proof goes through under the weaker conditions of our lemma. Let
    \[
J=
\begin{pmatrix}
(y_i^s)_i & (s x_i y_i^{s-1})_i\\
(r y_i x_i^{r-1})_i & (x_i^r)_i
\end{pmatrix}.
\]
be the Jacobian matrix. Then $p|s$ or $p|r$ implies that the rank of $J$ is equal to $2$ everywhere.
\end{proof}

From now on let $k$ be a field of characteristic $p>0$ and assume that $p\;|\;s$.
The key observation of this section is that if we assume that $p$ divides $s$, then the cotangent sheaf of $X_{r,s}$ has a filtration which allows to prove the existence of non-zero tensor power differential forms. 
The conormal exact sequence for $X_{r,s}$ reads as follows:
\[
0\rightarrow\mathcal O_{X_{r,s}}(-1,-s)\oplus\mathcal O_{X_{r,s}}(-r,-1)
\xrightarrow{\begin{pmatrix}
d_x{F_1} & d_xF_2 \\
0 & d_yF_2 \\
\end{pmatrix}}\operatorname{pr}_1^*\Omega_{\mathbb P^n_k}^1\oplus \operatorname{pr}_2^*\Omega_{\mathbb P^n_k}^1|_{X_{r,s}}\rightarrow \Omega^1_{X_{r,s}}\rightarrow0
\]
Indeed, since $X_{r,s}$ is smooth, the sequence is also left exact and $d_yF_1=0$ since $p\mid s$. Since the sections $d_xF_1$ and $d_yF_2$ are nowhere vanishing, they induce exact sequences of vector bundles
\begin{align*}
0&\rightarrow\mathcal O_{X_{r,s}}(-1,-s)
\xrightarrow{d_xF_1}\operatorname{pr}_1^*\Omega_{\mathbb P^n_k}^1|_{X_{r,s}}
\rightarrow E_x\rightarrow0,\\
0&\rightarrow\mathcal O_{X_{r,s}}(-r,-1)
\xrightarrow{d_yF_2}\operatorname{pr}_2^*\Omega_{\mathbb P^n_k}^1|_{X_{r,s}}
\rightarrow E_y\rightarrow0,
\end{align*}
where $E_x$ and $E_y$ are the cokernels of $d_xF_1$ and $d_yF_2$ respectively.
The vector bundles $E_x$ and $E_y$ have both rank $n-1$ and one can calculate that $\det E_x=\mathcal O_X(-n,s)$ and $
\det E_y=\mathcal O_X(r,-n)$ and therefore $
\omega_X=\det E_x\otimes\det E_y
=\mathcal O_X(r-n,s-n).$
\begin{lemma}\label{lemma:filtration}
    Assuming $p\mid s$ there is a short exact sequence 
    \begin{equation}\label{eq:defining}
    \begin{tikzcd}
	0 & {E_x} & {\Omega^1_{X_{r,s}}} & {E_y} & 0
	\arrow[from=1-1, to=1-2]
	\arrow[from=1-2, to=1-3]
	\arrow[from=1-3, to=1-4]
	\arrow[from=1-4, to=1-5]
\end{tikzcd}
    \end{equation}
    and it induces inclusions of vector bundles $\det E_x\otimes \bigwedge^{j}E_y\hookrightarrow\Omega_{X_{r,s}}^{n-1+j}$ for $0\leq j\leq n-1$. 
\end{lemma}
\begin{proof}
For the first assertion consider the commutative diagram of exact sequences
    \begin{equation*}
\begin{tikzcd}[ampersand replacement=\&, column sep=small]
0 \arrow[r]
\& \mathcal O_{X_{r,s}}(-1,-s) \arrow[r] \arrow[d, "d_xF_1"']
\& \mathcal O_{X_{r,s}}(-1,-s)\oplus\mathcal O_{X_{r,s}}(-r,-1) \arrow[r]
   \arrow[d, "{\left(\begin{smallmatrix} d_xF_1 & d_xF_2\\ 0 & d_yF_2\end{smallmatrix}\right)}"]
\& \mathcal O_{X_{r,s}}(-r,-1) \arrow[r] \arrow[d, "d_yF_2"]
\& 0 \\
0 \arrow[r]
\& \operatorname{pr}_1^*\Omega^1_{\mathbb P^n}|_{X_{r,s}} \arrow[r]
\& \operatorname{pr}_1^*\Omega^1_{\mathbb P^n}|_{X_{r,s}}\oplus\operatorname{pr}_2^*\Omega^1_{\mathbb P^n}|_{X_{r,s}} \arrow[r]
\& \operatorname{pr}_2^*\Omega^1_{\mathbb P^n}|_{X_{r,s}} \arrow[r]
\& 0.
\end{tikzcd}
\end{equation*}
The first assertion then follows from the snake lemma and the injectivity of $d_yF_2$. The second assertion follows from \cite[Exercise II.5.16]{Ha77}.
\end{proof}

\begin{proposition}\label{prop:filtrationforms}
    For $p\mid s$, $r\geq n$ and $r\geq \frac{n^2}{s}$ we have \begin{equation}
        H^0(X_{r,s}, (\Omega_{X_{r,s}}^1)^{\otimes (n-1)(r+n)})\neq 0
    \end{equation}
    Hence $X_{r,s}$ is neither separably rationally connected nor separably R-trivial. This holds in particular for $r=5,s=2,n=3$, i.e. the fourfold $X_{5,2}$.
\end{proposition}
\begin{proof}
By Lemma \ref{lemma:filtration} we have the following extreme cases:
\begin{itemize}
  \item  For $j=0$: a line subbundle
  \[
    \iota_0\colon \det E_x \hookrightarrow \Omega^{n-1}_{X_{r,s}}.
  \]
  \item For $j=n-1$: an isomorphism
  \[
    \iota_{n-1}\colon \det E_x\otimes\det E_y \xrightarrow{\ \sim\ } \Omega^{2n-2}_{X_{r,s}} = \omega_{X_{r,s}}.
  \]
\end{itemize}
Taking the tensor product, we get an inclusion \[
\iota :\roi_{X_{r,s}}(0,rs-n^2)\cong(\det E_x)^{\otimes r-n} \otimes (\omega_{X_{r,s}})^{\otimes n}\hookrightarrow ({\Omega_{X_{r,s}}^{n-1}})^{\otimes r-n}\otimes ({{\Omega_{X_{r,s}}^{2n-2}})^{\otimes n}}.
\]     
Moreover by \cite[Prop. 1.1.1(c), Prop. 1.1.2(b)]{Bookwedgetensor} we also have the inclusion (using $r\geq n$)
\[
j:({\Omega_{X_{r,s}}^{n-1}})^{\otimes r-n}\otimes ({{\Omega_{X_{r,s}}^{2n-2}})^{\otimes n}}\hookrightarrow ({{\Omega}_{X_{r,s}}^1})^{\otimes (n-1)(r+n)}.
\]
In conclusion if $r\geq \frac{n^2}{s}$, then $H^0(X_{r,s},\roi_{X_{r,s}}(0,rs-n^2))\neq 0$ and therefore $H^0(X_{r,s},({\Omega}_{X_{r,s}}^1)^{\otimes (n-1)(r+n)})\neq 0$. Finally, it follows from \cite[Chap. IV Cor. 3.8]{Kollar1996} that $X_{r,s}$ is not separably rationally connected and from Proposition \ref{prop:formsRtriviality} that $X_{r,s}$ is not universally $R$-trivial.
\end{proof}
Finally we compute the cohomology of $X_{r,s}$.
\begin{lemma}\label{lemma:cohomologyoffrob}
    \begin{align}
    h^i(X_{r,s}, \cal O_{X_{r,s}})=\begin{cases}
        1\,\,\,&\text{if}\,\,\,i=0;\\
        0\,\,\,&\text{if}\,\,\,0<i<2n-2;\\
        {{r}\choose{n}}{{s}\choose{n}}\,\,\,&\text{if}\,\,\,i=2n-2.
    \end{cases}
    \end{align}
    In particular $H^i(X_{r,s}, \cal O_{X_{r,s}})=0$ for all $i\geq 1$ if $r<  n$ or  $s<  n$.
\end{lemma}

\subsection{Frobenius incidence varieties as quotients of products of Fermat hypersurfaces}\label{section:Frobenius incidence varieties as quotients of products of Fermat hypersurfaces}
We now realize the Frobenius incidence $X_{r,s}$ as a quotient of a product of Fermat hypersurfaces. 
\begin{definition}
We denote Fermat hypersurfaces of degree $d$ and dimension $n$ by
\[
 F_{d,n}=\{x_0^d+\dots+x_{n+1}^d=0\}\subset \bb P_k^{n+1}.
    \]      
\end{definition}
Note that $F_{d,n}$ is smooth if $\Char k\nmid d$. 
\begin{proposition}\label{proposition:quotientoffermats}
Let $n\geq 2$ and $r,s\geq 1$ satisfy $rs>1$, and put $d=rs-1$.
Assume that $\operatorname{char}(k)\nmid d$ and that $k$ contains
a primitive $d$-th root of unity. Let $X_{r,s}\subset\bb P^n_k\times \bb P^n_k$ be the Frobenius incidence variety of dimension $2n-2$. Let
the group $G=\mu_d^{\times n+1}/\mu_d$,
where the denominator is the scalar diagonal subgroup, act on
$F_{d,n-1}\times F_{d,n-1}$ by
\[
[(\zeta_0,\ldots,\zeta_n)]\cdot([u_i],[v_i])
=
([\zeta_i u_i],[\zeta_i^r v_i]).
\]
Then
\[
X_{r,s}\sim_{\mathrm{bir}}
(F_{d,n-1}\times F_{d,n-1})/ G.
\]
\end{proposition}
\begin{proof}
On the open subset where all coordinates are nonzero, we define the rational map
\[
q:F_{d,n-1}\times F_{d,n-1}\dashrightarrow X_{r,s},
\qquad
([u_i],[v_i])
\longmapsto
\left(
\left[\frac{v_i^s}{u_i}\right],
\left[\frac{u_i^r}{v_i}\right]
\right).
\]

The relation $d=rs-1$ gives
\[
x_i y_i^s
=\frac{v_i^s}{u_i}
 \left(\frac{u_i^r}{v_i}\right)^s
=u_i^d,
\qquad
x_i^r y_i
=\left(\frac{v_i^s}{u_i}\right)^r
 \frac{u_i^r}{v_i}
=v_i^d,
\]
which implies that the image of $q$ is indeed contained in $X_{r,s}$.

Since the action of $G$ leaves the target coordinates unchanged, i.e.
\[
\frac{(\zeta_i^r v_i)^s}{\zeta_i u_i}
=\zeta_i^{rs-1}\frac{v_i^s}{u_i}
=\frac{v_i^s}{u_i},
\qquad
\frac{(\zeta_i u_i)^r}{\zeta_i^r v_i}
=\frac{u_i^r}{v_i},
\]    
$q$ factorises through $(F_{d,n-1}\times F_{d,n-1})/ G$.

It remains to show the injectivity and dominance. For the dominance note that every point of \[
{
V=X_{r,s}\cap
\left(\{x_0\cdots x_n\ne0\}\times
      \{y_0\cdots y_n\ne0\}\right).
}
\]
has a preimage after passing to the algebraic closure of $k$ and that dominance descends under field extensions. Let us homogenise with respect to $x_n$ and $y_n$ and let $p=(X_0,\dots,X_{n-1},Y_0,\dots,Y_{n-1})\in V$. Then by the definition of $q$, \(q(u,v)=p\) means exactly that
\[
\frac{v_i^s}{u_i}=X_i,\qquad
\frac{u_i^r}{v_i}=Y_i
\qquad(0\le i<n).
\]
These equations are equivalent to
\[
u_i^d=X_iY_i^s,\qquad
v_i=\frac{u_i^r}{Y_i}.
\]
Indeed, substituting the second equation into the first gives
$
\frac{v_i^s}{u_i}
=\frac{u_i^{rs-1}}{Y_i^s}
=\frac{u_i^d}{Y_i^s}.
$ 
Suppose
\[
q(u,v)=q(u',v')=(x,y).
\]
Then
\[
u_i^d=X_i Y_i^s=(u_i')^d.
\]
Since all coordinates are nonzero, there exist \(\zeta_i\in\mu_d\) such that
\[
u_i'=\zeta_i u_i,
\qquad \zeta_n=1.
\]
and this also implies that
\[
v_i'=\frac{(u_i')^r}{Y_i}
=\zeta_i^r\frac{u_i^r}{Y_i}
=\zeta_i^r v_i.
\]
Therefore
\[
(u',v')=(\zeta_i)\cdot(u,v),
\]
so the two points define the same point of \(U/G\), i.e. the two points lie in the same $G$-orbit. 

 Finally, \(\operatorname{char}(k)\nmid d\) ensures separability, so the induced dominant, generically one-to-one map is birational.
\end{proof}
We consider other quotients of products of Fermat hypersurfaces.
Let $I$ be a nonempty subset of $\{0,\dots,n+1\}$. In the group $\Aut(F_d)$ we find subgroups $H_I=\mu_d$ which act on the coordinates associates to the elements of $I$ by multiplication with $\zeta$.

\begin{lemma}\label{lemma_rational_fermat_quotiens}
$$F_{d,n}/\mu_d^{n+2}\cong\mathbb P^n.$$
The same holds for products, i.e. given \[
X=\prod_{\alpha=1}^{r}F_{d,n_\alpha},
\qquad
G=\prod_{\alpha=1}^{r}
\bigl(\mu_d^{n_\alpha+2}/\mu_d\bigr),
\]
then
\[
X/G\cong\prod_{\alpha=1}^{r}\mathbb P^{n_\alpha}.
\]
\end{lemma}
\begin{proof}
    Consider the morphism
\[
F_{d,n}\longrightarrow
H:=\left\{\sum_{i=0}^{n+1}z_i=0\right\}\subset\mathbb P^{n+1},
\qquad
[x_0:\cdots:x_{n+1}]
\longmapsto[x_0^d:\cdots:x_{n+1}^d].
\]
The morphism is invariant under coordinatewise multiplication by \(d\)-th roots of unity, and its geometric fibres are precisely the orbits - this can be seen for example looking at charts and their invariant rings. The second assertion can also be proved on charts, keeping track of how they are glued.
\end{proof}

\subsection{The Shioda--Katsura construction}
In this section let $k$ be a field. The following example will be our main example of an abelian group action.
\begin{definition}\label{ex:charactersonfermat}
   Assume that $k$ contains a primitive $d$-root of unity $\zeta\in k$ and let  $$\mu_d^{\times n+2}=\oplus ^{n+2}\mu_d=\oplus ^{n+2}\langle \zeta\rangle$$ denote the direct sum of $d$-the roots of unity with the natural action on $\bb P^{n+1}_k$. We denote by $$M_{d,n+2}:=\mu_d^{\times n+2}/\mu_d\subset \Aut(\bb P_k^{n+1})$$ its quotient by the diagonal action of $\mu_d$.
\end{definition}
\begin{lemma}
$M_d$  acts faithfully on $\Aut(\bb P_k^{n+1})$.
    Furthermore, the set of characters $M_d\to \bb C^\times$ is in one to one correspondence with the tuples
    $a=(a_0,\dots,a_{n+1})\in \bb Z/d$ such that $\sum a_i\equiv 0\; (d)$. This correspondence is given by taking \[\chi_a(\zeta^{b_0},\dots,\zeta^{b_{n+1}}):=\zeta^{\sum_ia_ib_i}.
    \]
\end{lemma}
\begin{proof}
    Note that a character of \(\mu_d^{\times n+2}\) descends to \(M_{d,n+2}\)
    if and only if $\sum a_i\equiv 0\; (d)$.
\end{proof}
As explained in the introduction, an important part of the strategy to prove our main theorem is to use the character criterion Proposition \ref{prop:charactercrit} for a subgroup $H$ of $G=\prod\mu_d^{n+2}/\mu_d$ acting on (products of) Fermat hypersurfaces to obtain information about their torsion orders.  
We begin by recalling the Shioda--Katsura \cite{Shiodakatsura} construction which allows us to replace a Fermat factor $F_{d,r+s}$ with two Fermat factors of lower dimension $F_{d,r},F_{d,s}$. This in turn replaces the characters of $F_{d,r+s}$ with characters which are simpler to understand combinatorially. We finish the section with lemmas making further reductions.

\begin{definition}
Let
\[
F_{d,r}
=
\left\{\sum_{i=0}^{r+1}x_i^d=0\right\}
\subset \mathbb P^{r+1}_{k},
\qquad
F_{d,s}
=
\left\{\sum_{j=0}^{s+1}y_j^d=0\right\}
\subset \mathbb P^{s+1}_{k}.
\]
\begin{enumerate}
    \item For tuples $
\alpha\in(\mathbb Z/d)^{r+2}$ and $
\beta\in(\mathbb Z/d)^{s+2} $ satisfying $\sum_i\alpha_i=\sum_j\beta_j=0$
and their corresponding characters
\[
\chi_\alpha([\zeta_0,\ldots,\zeta_{r+1}])
=
\prod_{i=0}^{r+1}\zeta_i^{\alpha_i},
\qquad
\chi_\beta([\eta_0,\ldots,\eta_{s+1}])
=
\prod_{j=0}^{s+1}\eta_j^{\beta_j}.
\]
we define the product character by
\[
\chi_{\alpha,\beta}(g,h)
:=
\chi_\alpha(g)\chi_\beta(h).
\]
\item 
Fix a primitive $d$-th root of unity $\zeta_d$ and put
$A=\mathbb Z[1/d,\zeta_d]$. For every extension $L/\mathbb C$,
define the \emph{character projector}
\[
e_{\alpha,\beta}
:=
\frac{1}{d^{r+s+2}}
\sum_{\substack{g\in M_{d,r+1}\\ h\in M_{d,s+1}}}
\chi_\alpha(g)^{-1}\chi_\beta(h)^{-1}(g,h)_*
\]
on
$\operatorname{CH}_0((F_{d,r}\times F_{d,s})_L;A)$,
where $(g,h)$ acts by $(x,y)\mapsto(gx,hy)$.
\end{enumerate}
\end{definition}
In (ii), $e_{\alpha,\beta}$ may equivalently be defined by the composition
\begin{equation}\label{functoriality_pushforward}
e_{\alpha,\beta}
=
e_\alpha^{(1)}\circ e_\beta^{(2)},    
\end{equation}
where the superscripts indicate the factor on which each
projector acts. These two operators commute. This follows from the functoriality of pushforward
$
(g,\mathrm{id})_*\circ(\mathrm{id},h)_*=(g,h)_*.$

We continue to let $A=\mathbb Z[1/d,\zeta]$, where $\zeta$ is a primitive $d$-root of unity in $\bb C$.  In the following, whenever we consider an action on a product with a $k$-variety $T$, we assume that the action on $T$ is trivial.
\begin{lemma}\label{lemma_character_splitting}
Let $\alpha=(\rho,\sigma)$ for $r,s\geq 1$ and $\rho \in \bigoplus_{i=0}^{r}{\bb Z/d}$ and $\sigma \in \bigoplus_{i=0}^{s+1}{\bb Z/d}$.
    For any proper $k$-variety $T$ and field extension $L/\bb C$ there exists an isomorphism of $A$-modules
    \[
    e_{\alpha}A_0((F_{d,r+s}\times T)_L, A)\to e_{(\rho, -\sum \rho), (\sum \rho, \sigma)}A_0((F_{d,r}\times F_{d,s} \times T)_L, A).
    \]
\end{lemma}
\begin{proof}
   Let $\zeta$ be a $2d$-th root of unity such that $\zeta^d=-1$. Then Shioda--Katsura \cite[Lem. 1.1]{Shiodakatsura} (see also \cite[Prop. 1.2]{CT_cubics2017} for a generalization) have observed that the rational map \begin{align*}
 \Phi: F_{d,r}\times F_{d,s} &\dashrightarrow F_{d,r+s}\\
   ([x_0:\dots:x_{r+1}],[y_0:\dots:y_{s+1}])
&\mapsto
[x_0/x_{r+1}:\dots:x_r/x_{r+1}:
 \zeta y_1/y_0:\dots:\zeta y_{s+1}/y_0].
   \end{align*}
    has degree $d$.  
    
    Consider the subgroup \[
    H:=\{[\zeta:...:\zeta:1],[1:\zeta...:\zeta] \mid \zeta\in \mu_d\}\cong \mu_d.
    \]
    of $G=(\mu_d^{r+2}/\mu_d)\times(\mu_d^{s+2}/\mu_d)$.
The homomorphism
\[
q:G\longrightarrow J:=\mu_d^{r+s+2}/\mu_d,\qquad
(g,h)\longmapsto
\bigl[(g_i/g_{r+1})_{i=0}^r,(h_j/h_0)_{j=1}^{s+1}\bigr]
\]
is surjective with kernel $H$. The map $\Phi$ is equivariant
with respect to $q$. The character $\alpha=(\rho,\sigma)$
on $J$ pulls back to
$\beta=((\rho,-\sum\rho),(\sum\rho,\sigma))$.
$\Phi$ induces a birational isomorphism
   \[
F_{d,r+s}\times T
\ \sim_{\mathrm{bir}}\
\bigl(F_{d,r}\times F_{d,s}\times T\bigr)/H
\]
and 
therefore by Lemma \ref{lemma:characterretsriction}
we get the desired isomorphism
\[
e_\alpha A_0((F_{d,r+s}\times T)_L;A)
\xrightarrow{\sim}
e_\beta A_0((F_{d,s}\times F_{d,r}\times T)_L;A).
\]
\end{proof}

\begin{notation}
   We abbreviate the identification (via isomorphism) of the images of $e_{\alpha}=(\rho,\sigma)$ and $e_{(\rho, -\sum \rho), (\sum \rho, \sigma)}$ in Lemma \ref{lemma_character_splitting} by
   $$(\rho,\sigma)=((\rho, -\sum \rho),(\sum \rho, \sigma)).$$
\end{notation}
    We note the following simple lemma which will come in handy and which we will use regular and without always referencing it in the following:    \begin{lemma}\label{lemma_permutation}
        \begin{enumerate}
            \item (Permuation of factors.) Let \(\tau:(F_{d,n})^m\to (F_{d,n})^m\) be a permutation of the factors. Then $\tau_*e_{\alpha_{1},\dots, \alpha_{m}}\tau_*^{-1}=e_{\alpha_{\tau(1)},\dots, \alpha_{\tau(m)}}$. In particular, $e_{\alpha_{1},\dots, \alpha_{m}}=0$ if and only if $e_{\alpha_{\tau(1)},\dots, \alpha_{\tau(m)}}=0$.
            \item (Permutation of entries.) Let
\[
\tau:F_{d,n}\longrightarrow F_{d,n},\qquad
[u_0:\dots:u_{n+1}]\longmapsto[u_{\tau(0)}:\dots:u_{\tau(n+1)}],
\]
be a permutation of entries. Then $
\tau_*e_{(\alpha_0,\dots,\alpha_{n+1})}\tau_*^{-1}=e_{(\alpha_{\tau(0)},\dots,\alpha_{\tau(n+1))}}.$ In particular, $e_{\alpha_{1},\dots, \alpha_{n+1}}=0$ if and only if $e_{\alpha_{\tau(1)},\dots, \alpha_{\tau(n+1)}}=0$.
\item (Multiplication of entries by units.) If $u\in (\bb Z/d)^\times$, then $e_\alpha=0$ if and only if $e_{u\alpha}=0$, where $u\alpha=(u\alpha_,\dots, u\alpha_{n+1})$.
        \end{enumerate}
    \end{lemma}
    \begin{proof}
        
The first two assertions follow by replacing $g$ by
$\tau g\tau^{-1}$ in the defining character sum.

For the last assertion, the automorphism of
$A=\bb Z[1/d,\zeta_d]$ sending $\zeta_d$ to $\zeta_d^u$
induces a semilinear automorphism $\sigma_u$ of the Chow
group with coefficients in $A$. By definition,
\[
\sigma_u e_\alpha\sigma_u^{-1}=e_{u\alpha}.
\]
The assertion follows.
\end{proof}
   
\begin{lemma}\label{lemma_characters_alpha_-alpha}
    For every non-trivial character $\alpha$ on a Fermat curve $F_{d,1}$ we have that
    $$e_{\alpha,-\alpha}\CH_0((F_{d,1}\times F_{d,1}\times T)_L,A)=0$$
    for all smooth projective $k$-varieties $T$ and field extensions $L/k$.
\end{lemma}
\begin{proof}
Let $H=\{(g,g)\mid g\in \mu_9^3/\mu_9\}\subset (\mu_9^3/\mu_9)^2$ be the diagonal subgroup. Then one can show explicitly that $F_{d,1}\times F_{d,1}/H$ is birational to $\bb P^2_k$. Indeed, writing the two Fermat curves as $u_0^d+u_1^d+u_2^d=0 $ and $
v_0^d+v_1^d+v_2^d=0,$
an explicit birational map is given by $(F_{d,1}\times F_{d,1})/H_d\dashrightarrow\mathbb P_k^2,
\;
([u_i],[v_i])\longmapsto
\left[\frac{v_0}{u_0}:\frac{v_1}{u_1}:\frac{v_2}{u_2}\right].$
    The character $\chi_{(\alpha,-\alpha)}$ acts trivially on $H$, since  $\chi_{(\alpha,-\alpha)}(g,g)=\chi_{\alpha}(g)\chi_{-\alpha}(g)=1.$
    Since it is non-trivial and by what we have remarked $(F_{d,1}\times F_{d,1})_H$ is rational, Lemma \ref{lemma_character_rational_quotients} implies the statement.
\end{proof}

\begin{lemma}\label{lemma_characters_sum_or_entry_0}
    If $\alpha\neq 0$ has a zero entry or a pair of entries which sum to zero mod $d$, then
    $$e_\alpha \CH_0((F_{d,n}\times T)_L,A)=0)$$
    for all $k$-varieties $T$ and field extensions $L/k$.
\end{lemma}
\begin{proof}
    Let $\emptyset\neq I\subsetneq \{0,\dots, n\}$ such that $\sum_{i\in I}\alpha_i=0$. In other words this divides the entries of $\alpha$ into blocks whose entries sum up to zero and this exists by our assumption. Let $H=\mu_9$ act by multiplication on the coordinates indexed by $I$. More precisely, let \(J=I^c\), where \(I\sqcup J\) is the full set of coordinate indices of \(F_{d,n}\). For the action
\[
\zeta\cdot[x_i]_{i\in I\sqcup J}
=[(\zeta x_i)_{i\in I},(x_j)_{j\in J}],
\]
one has
\[F_{d,n}/H\ \sim_{\mathrm{bir}}\
\mathbb P_k^{|I|-1}\times\mathbb P_k^{|J|-1}.
\]
Indeed, consider the \(H\)-invariant rational map
\[
F_{d,n}\dashrightarrow
\mathbb P^{|I|-1}\times\mathbb P^{|J|-1},
\qquad
[x]\longmapsto([x_i]_{i\in I},[x_j]_{j\in J}).
\]
Given representatives \(a=(a_i)\) and \(b=(b_j)\) of a general point of the target, its preimages have the form
\[
[(t a_i)_{i\in I},(b_j)_{j\in J}],
\]
where the Fermat equation becomes
\[
t^d\sum_{i\in I}a_i^d+\sum_{j\in J}b_j^d=0.
\]
Thus
\[
t^d=-\frac{\sum_{j\in J}b_j^d}
{\sum_{i\in I}a_i^d}.
\]
The $d$ choices of \(t\) form exactly one \(H\)-orbit.

Since the character $\alpha$ is non-trivial, $\alpha|_H=1$ and $F_{d,n}/H$ is rational, Lemma \ref{lemma_character_rational_quotients} implies the statement.
\end{proof}

\begin{lemma}\label{lem:rational-cubic-surface}
Let $k$ be algebraically closed and $\mathrm{char}(k)\neq 3$.
We consider the character $\chi_{(1,4,6,7)}:\mu_9^4/\mu_9\to \mu_9, \; [\zeta_0,\zeta_1,\zeta_2,\zeta_3]
\longmapsto
\zeta_0\zeta_1^4\zeta_2^6\zeta_3^7$. Let
\[
H:=\ker (\chi_{(1,4,6,7)})=
\left\{
[\zeta_0,\zeta_1,\zeta_2,\zeta_3]\in \mu_9^4/\mu_9
\;\middle|\;
\zeta_0\zeta_1^4\zeta_2^6\zeta_3^7=1
\right\}.
\]
A smooth projective model $(F_{9,2})_H$ of $F_{9,2}/H$ is rational.

This implies that for every smooth projective complex variety $T$
and every extension $L/k$,
\begin{equation}\label{eq:surface-character-vanishing}
e_{(1,4,6,7)}
\operatorname{CH}_0((F_{9,2}\times T)_L;A)=0,
\end{equation}
and
\begin{equation}\label{eq:curve-character-vanishing}
e_{(1,2,6),(4,7,7)}
\operatorname{CH}_0((C\times C\times T)_L;A)=0.
\end{equation}
\end{lemma}
\begin{proof}
    First note that since $1+4+6+7=18\equiv0\pmod9$, the character and its kernel
are well-defined.
We are going to show that is birational to the smooth (here $\mathrm{char}(k)\neq 3$ is needed), and therefore rational, cubic surface \[
S=\{t^3=a^2b+b^2c+c^2a\}\subset\mathbb P^3_{k}.
\]
$S$ is also called a Delsarte surface, which by definition is a surface defined by a sum of four monomials. These are always dominated by some Fermat surface (see \cite{ShiodaDelsarte} and \cite[Sec. 4]{LiedtkeSchütt}).
In our case there exists the
birational map
\[
F_{9,2}/\ker\chi_{(1,4,6,7)}\dashrightarrow S.
\]
\[
[u_0:u_1:u_2:u_3]\longmapsto
[a:b:c:t]
=
[u_0^3u_1^6:\ u_1^3u_3^6:\ u_0^6u_3^3:\
-u_0^2u_1^2u_2^3u_3^2]
\]
Let us give more details. Denote \(F=F_{9,2}\), \(G=\mu_9^4/\mu_9\), and
\(H=\ker\chi\), where \(\chi=\chi_{(1,4,6,7)}\).
First note that the image lies in \(S\), since
\[
\begin{aligned}
a^2b+b^2c+c^2a
&=u_0^6u_1^6u_3^6
  (u_0^9+u_1^9+u_3^9)\\
&=-u_0^6u_1^6u_2^9u_3^6=t^3,
\end{aligned}
\]
since $u_0^9+u_1^9+u_3^9=-u_2^9$.
$\phi\colon F\dashrightarrow S$ is defined on the dense open \(u_0u_1u_2u_3\ne0\).
The ratios \(a/t,b/t,c/t\) transform under \(G\) by
\(\chi,\chi^7,\chi^4\), respectively. Thus \(\phi\) is \(H\)-invariant
and descends to a rational map \(F/H\dashrightarrow S\). To be more precise, let Let \(F^\circ=\{u_0u_1u_2u_3\ne0\}\subset F_{}\). On the chart \(u_2=1\), put \(x_i=u_i/u_2\) for \(i=0,1,3\). Then \(F^\circ=\operatorname{Spec}R\), where
\[
R=\frac{k[u_0^{\pm1},u_1^{\pm1},u_3^{\pm1}]}
        {(u_0^9+u_1^9+u_3^9+1)}.
\]
The group \(H\) acts on \(F^\circ\) by coordinate scaling 
and \(\phi\) maps \(F^\circ\) into the chart \(S_t=\{t\ne0\}\cap S\). Write \(X=a/t,\ Y=b/t,\ Z=c/t\) for the coordinates on that chart. The pullback is
\[
\phi^\#:\frac{k[X,Y,Z]}{(X^2Y+Y^2Z+Z^2X-1)}
\longrightarrow R,
\qquad
(X,Y,Z)\longmapsto
\left(-\frac{u_0u_1^4}{u_3^2},\
      -\frac{u_1u_3^4}{u_0^2},\
      -\frac{u_0^4u_3}{u_1^2}\right).
\]
For example, if \(g=[\zeta_0,\zeta_1,\zeta_2,\zeta_3]\), then the first pullback is multiplied by
\[
\frac{(\zeta_0/\zeta_2)(\zeta_1/\zeta_2)^4}{(\zeta_3/\zeta_2)^2}
=\zeta_0\zeta_1^4\zeta_2^6\zeta_3^7
=\chi(g).
\]
The other two pullbacks are multiplied by \(\chi(g)^7\) and \(\chi(g)^4\). For \(h\in H=\ker\chi\), all three are \(1\). This implies that the three generators land in \(R^H\), and the ring map factors as
\[
k[S_t]\longrightarrow R^H\hookrightarrow R.
\]
Taking spectra reverses the arrows and gives
$F^\circ\longrightarrow F^\circ/H\longrightarrow S_t.$

In order to prove birationality, lett \(K=k(F)\) and
\[
U=-\frac{u_1^9}{u_2^9},\qquad
V=-\frac{u_0^9}{u_2^9},\qquad
W=-\frac{u_3^9}{u_2^9}.
\]
Then \(E:=k(U,V,W)=K^G\). Indeed, \(K\) is generated over \(E\) by
\(u_0/u_2,u_1/u_2,u_3/u_2\), whose ninth powers lie in \(E\).
Thus \([K:E]\le 9^3\), while \(G\) acts faithfully on \(K\) over \(E\)
and has order \(9^3\). Since \(z:=a/t\) has character \(\chi\),
its stabilizer in \(G\) is \(H\), so \(K^H=E(z)\). Indeed, $[G:H]=9$, $E(z)\subset K^H$ and $z$ has $9$ elements in its Galois orbit. 

Now let \(M=k(a/t,b/t,c/t)\subseteq K\) be the function field of the
image of $\phi$ or equivalently of the quotient field of the image of $\phi^\sharp$. By \(H\)-invariance, \(M\subseteq K^H\). Conversely,
\[
U=\frac{a^2b}{t^3},\qquad
V=\frac{ac^2}{t^3},\qquad
W=\frac{b^2c}{t^3},
\]
so \(M\) contains \(E(z)=K^H\). Hence \(M=K^H\). In sum,
$$M=k(S)\xhookrightarrow{\cong}k(F/H)=K^H\hookrightarrow K=k(F).$$
The induced
map \(F/H\dashrightarrow S\) is thus birational.



Equality (\ref{eq:surface-character-vanishing}) follows from Lemma \ref{lemma_character_rational_quotients} since $(F_{9,2})_H$ is rational, $\chi_{(1,4,6,7)}\neq 1$ and by definition $\chi_{(1,4,6,7)}|_H=1$.

By Lemma \ref{lemma_character_splitting},
$$(1,6,4,7)=((1,6,2),(7,4,7)).$$
Since by Lemma \ref{lemma_permutation} we are allowed to permute entries, (\ref{eq:curve-character-vanishing}) follows from (\ref{eq:surface-character-vanishing}).
\end{proof}


\section{Proof of the main theorems: stably $\bb A^1$-connected rationally connected complex variety that are not $\bb A^1$-connected}\label{section_proof_main_thm}
In this section we prove our main theorems.
\subsection{The weak conic bundle}
In this section we show the following theorem:
\theoremmain*
As explained in the introduction, our candidate is $X_{5,2}$.
\begin{lemma}\label{lemma:even}
 Let $k$ be an arbitrary field of characteristic different from $2$ and $X_{5,2}$ as in Definition \ref{definition_frob_incidence_var}. Then $\Tor(X_{5,2})\;|\; 2$.
\end{lemma}
\begin{proof}
    Consider $X_{5,2}$ as a weak conic bundle via the projection $$\pi:X_{5,2}\to \bb P^3_k$$ to the $x$-coordinates. The generic fiber $X_\eta$ of $\pi$ is a smooth quadric. The statement then follows from Proposition \ref{lemma:divisibility} and the facts that $\Tor(X_\eta)\in\{1,2\}$ and $\Tor(\bb P^3_k)=1$. 
\end{proof}

\begin{lemma}\label{lemma:odd}
   Let $k=\bb C$ and $X_{5,2}$ as in Definition \ref{definition_frob_incidence_var}. Then  $\Tor(X_{5,2})$ is odd.
\end{lemma}
\begin{proof}
    Let $X=F_{9,2}\times F_{9,2}$, $\Gamma=\mu_9^4/\mu_9$, $G=\Gamma^2$ and $H=\{(\zeta,\zeta^5\;|\;\zeta\in \Gamma\}\subset G$. Let $A=\bb Z[\frac{1}{3}, \zeta_9]$. We are going to show that $\Tor^A(X_{5,2})=1$. Since $A$ is a flat $\bb Z[\frac{1}{3}]$ module, this implies that $\Tor^{\bb Z[\frac{1}{3}]}(X_{5,2})=1$ which implies that $\Tor(X_{5,2})\mid 3^n$ for some $n\in \bb N$.
 By Proposition \ref{proposition:quotientoffermats} and Lemma \ref{lemma_rational_fermat_quotiens} we have that  $$X_{5,2}\sim_{\mathrm{bir}}X/H$$
    and 
    $$X/G\sim_{\mathrm{bir}} \bb P^2\times \bb P^2.$$
    In order to show that $\Tor^A(X_{5,2})=1$, by Proposition \ref{prop:charactercrit} it therefore suffices to show that $\Tor^A(X_G)|1$, which holds since $X_G$ is rational, and $e_\chi A_0(X_L;A)=0$ for every $L/\bb C$ and every nontrivial character $\chi$ with $\chi|_H=1$. This exemplifies the virtue of Proposition \ref{prop:charactercrit}. It allows to reduce the calculation of the torsion order of a quotient to the calculation of the action of characters on the Chow groups of zero cycles the variety the quotient is taken of. 

    We first note that a character $$\chi|_H=(\alpha,\beta)|_H=1\Leftrightarrow \alpha+5\beta=0 \Leftrightarrow \beta=-2\alpha.$$  
    Indeed, this follows from \[
\begin{aligned}
\chi_{\alpha,\beta}(g,g^5)
&=\chi_\alpha(g)\chi_\beta(g^5)\\
&=\chi_\alpha(g)\chi_\beta(g)^5\\
&=\chi_{\alpha+5\beta}(g),
\end{aligned}
\]
where $g\in \mu_9^4/\mu_9$ and the fact that $10\equiv 1(9)$. It therefore remains to show that 
$$e_{\alpha,-2\alpha}A_0((F_{9,2}\times F_{9,2})_L, A)=0$$
for all $\alpha\neq 0$ satisfying $\sum \alpha_i=0$.

By Lemma \ref{lemma_characters_sum_or_entry_0} and using the sum condition, one gets that up to permutation and multiplication the $\alpha$ for which one needs to check the above equality are
\[
(1,1,1,6),\quad(1,1,2,5),\quad(1,1,3,4),\quad(1,2,3,3),\quad(1,4,6,7).
\]

Lemma \ref{lem:rational-cubic-surface} takes care of the character $(1,4,6,7)$, setting $T=F_{9,2}$ and noting that by $(\ref{functoriality_pushforward})$ it suffices to show that $e_{\alpha}\otimes\mathrm{id}=0$. Applying Lemma \ref{lemma_character_splitting}, i.e. the identification
\[
(a,b,c,d)
=
\bigl((a,b,-a-b),(a+b,c,d)\bigr)
\]
to both $F_{9,2}$ identifies the image indexed by
$(\alpha,-2\alpha)$ with an image on $(F_{9,1})^4$ indexed by four
curve characters. The first two come from $\alpha$, and the
last two from $-2\alpha$:
\[
\begin{array}{c|cc|cc}
\alpha
&
\multicolumn{2}{c|}{\text{from }\alpha}
&
\multicolumn{2}{c}{\text{from }-2\alpha}
\\ \hline
(1,1,1,6)
& (1,1,7) & (1,2,6)
& (4,7,7) & (5,6,7)
\\
(1,1,2,5)
& (1,1,7) & (2,2,5)
& (4,7,7) & (5,5,8)
\\
(1,1,3,4)
& (1,1,7) & (2,3,4)
& (4,7,7) & (1,3,5)
\\
(1,2,3,3)
& (1,2,6) & (3,3,3)
& (3,7,8) & (1,3,5)
\end{array}
\]
In order to show that the curve characters induce the zero map, we may commute these. 
The curve characters in the first row induce the zero map by Lemma \ref{lem:rational-cubic-surface} and the curve characters in the second and fourth row induce the zero map by Lemma \ref{lemma_characters_alpha_-alpha} since $-(2,2,5)=(7,7,4)$ and $-(1,2,6)=(8,7,3)$. 
That the curve characters in the third row induce the zero map can be seen as follows:
\[
\begin{aligned}
\bigl((2,3,4),(1,3,5)\bigr)
&= (2,3,1,3)\\
&\overset{\mathrm{perm.}}{\longleftrightarrow}(1,2,3,3)\\
&=
\bigl((1,2,6),(3,3,3)\bigr).
\end{aligned}
\]
The first identification uses
$(1,3,5)\sim(5,1,3)$.
The resulting four curve characters include
$(1,2,6)$ and the unchanged character $(4,7,7)$ and therefore again Lemma \ref{lem:rational-cubic-surface} applies.
\end{proof}

\begin{proof}[Proof of Theorem \ref{theoremmain}]
    Let $A= W(\bar{\bb F}_2)$. and denote $K=\Frac (A)$ and by $k$ the residue field. We consider the following degeneration: 
    $$X:=\{\sum_{i=0}^3x_iy_i^2=\sum_{i=0}^3 y_ix_i^5=0\}\subset \bb P^3_A\times \bb P^3_A$$
    This is the constant family of the frobenius incidence variety for $p=s=2, r=5$. We denote the generic fiber by $X_K$ and the special fiber by $X_k$.

We make a preliminary remark on how to obtain the theorem, which is formulated over the complex numbers, by working over the base $A$. The field $\bar{K}$ is algebraically closed of characteristic \(0\) and has cardinality \(2^{\aleph_0}\). Indeed, the underlying set of the Witt ring is \((\overline{\mathbb F}_2)^{\mathbb N}\), and taking fractions and then an algebraic closure preserves this cardinality. Therefore,
$
\operatorname{trdeg}_{\mathbb Q}\bar{K}
=2^{\aleph_0}
=\operatorname{trdeg}_{\mathbb Q}\mathbb C.$
Since two algebraically closed fields are isomorphic if and only if they have the same characteristic and the same transcendence degree over their prime fields we get a noncanonical field isomorphism
$\iota:\bar{K}\xrightarrow{\sim}\mathbb C.$
Being universally $\CH_0$-trivial and universally $R$-trivial can easily be seen to be invariant under the base change along $\iota$ (and its inverse). We may therefore prove the required properties for $X_{\bar{K}}$.
    
    By Proposition \ref{prop_specialisation_universal_R_triviality} we need to show the following properties of $X$:
    \begin{enumerate}
        \item $X_k$ is smooth.
        \item $X_k$ is not universally $R$-trivial.
        \item $X_{\bar{K}}$ admits a decomposition of the diagonal.
        \item $X_K$ is rationally connected.
    \end{enumerate}
We next show each of these properties, finishing the proof.
    
    (i) holds by Lemma \ref{lemma_Frob_var_smooth}.

    (ii) By Prop. \ref{prop:filtrationforms}, $H^0(X_{r,s}, \Omega_{X_{r,s}}^{\otimes (n-1)(r+n)})=H^0(X_{5,2}, \Omega_{X_{5,2}}^{\otimes 16})\neq 0$ and therefore by Proposition \ref{prop:formsRtriviality}, $R(X_k)>1$.

(iii) This follows from Lemmas \ref{lemma:even} and \ref{lemma:odd}.

    (iv) Consider $X_K$ as a weak conic bundle via the projection $$\pi:X_K\to \bb P^3_K$$ via the projection to the $x$-coordinates. Indeed, the generic fiber is a smooth conic and since the base is rational, Tsen's theorem implies that $X_K$ is rationally connected.   
\end{proof}

\subsection{An example with coprime unirational parametrizations}

\theoremmaincpup*
\begin{proof}
    We first define the example: Put $R=k[\lambda]_{(\lambda)}$, $a=1+s^6+t^6$ and over $\bb A^2_{s,t}\times R$ consider the conic
\begin{equation}
    \{Q(v)=v_0^2-sv_1^2-tv_2^2=0\}\subset \bb P^2_{[v_0:v_1:v_2]}
\end{equation}
and cubic
\begin{equation}
\{N(w)=w_0^3+sw_1^3+s^2w_2^3
    -3sw_0w_1w_2-tw_3^3=0\}\subset \bb P^5_{[z_0:z_1:w_0:w_1:w_2:w_3]}.
\end{equation}
Let $\cal X\subseteq \bb P^2\times\bb P^5\times\bb P^2 \times R$
be the closure of the complete intersection of bidgeree type $(0,3),(2,2)$ defined by
\begin{equation}\label{eq:sevenfold}
    \begin{cases}
        N(w)=z_0^3,\\
        (z_0^2-az_1^2)Q(v)=\lambda z_0w_0v_0^2
    \end{cases}
\end{equation}
in $ \bb P^2\times\bb P^5\times\bb A^2_{s,t} \times R$.
We consider the degeneration of $\cal X$ over the DVR $R$.
Put $K=k(\lambda)$ and denote by $Y$ and $V$ the
special and geometric generic fibers, respectively.
We will show that any smooth projective resolution
$\tilde V\to V$ has the required properties.
We write $Y$ for the special fibre and $V$ for the geometric generic fibre. We will show that a resolution of singularities $\tilde V\to V$ has all the required properties.
\begin{lemma}
 $V$ is integral of dimension seven and admits dominant
rational maps $\mathbb{P}^7_{\bar K} \dashrightarrow V$ of degrees two and nine.
\end{lemma}
\begin{proof}
    We first construct the degree $2$ parametrisation. We consider the projection
\[
\pi_2\colon V_k\dashrightarrow B_2,\]
\[\bigl(s,t,[1:z:w_0:w_1:w_2:w_3],[v_0:v_1:v_2]\bigr)
\longmapsto (s,t,z,w_0,w_1,w_2,w_3).
\]
onto its image.
Since \(t=H/w_3^3\) on \(B_2\), the coordinates
\(s,z,w_0,w_1,w_2,w_3\) identify \(B_2\) with the open subset
\(w_3\ne0\) of \(\mathbb A^6_k\). In particular,
$K_2:=k(B_2)=k(s,z,w_0,w_1,w_2,w_3).$
Over the generic point of \(B_2\), the remaining equation cuts out
the conic \(C\subset\mathbb P^2_{K_2}\) given by
\[
(1-az^2-\lambda w_0)v_0^2
  -(1-az^2)(sv_1^2+tv_2^2)=0,
\qquad a=1+s^6+t^6,\quad t=H/w_3^3.
\]
The three diagonal coefficients are nonzero, so \(C\) is smooth and
geometrically integral. Its open subset \(v_0\ne0\) lies in the chart
used to construct \(V_k\). Thus \(\pi_2\) is dominant and
\(k(V_k)=K_2(C)\). The strategy is now to perform a base change along a double cover $B'_2$ of $B_2$ such that the base change of $V$ along $B'_2\to B_2$ is the required parametrization:
$$\xymatrix{
V' \ar[d] \ar[r] &V\ar[d]\\
B_2' \ar[r] &B_2}$$
On the open subset \(B_2^\circ\subset B_2\) where \(st\ne0\), adjoin an affine coordinate \(\theta\) and define
\[
B_2'=\{(b,\theta)\in B_2^\circ\times\mathbb A^1_k
       \mid s(b)\theta^2+t(b)=0\}.
\]
The double cover is the projection \(B_2'\to B_2^\circ\), \((b,\theta)\mapsto b\). It is finite étale of degree two, and \(k(B_2')=K_2(\sqrt{-t/s})\), since \(-t/s\) has odd valuation \(-3\) along \(w_3=0\).
Let \(V'\) be the component of \(V\times_{B_2}B_2'\) dominating \(B_2'\), taking the fibre product on the open where the projection is defined. Its generic fibre is \(C_L\), so \(k(V')=L(C_L)=L(r)\) because \(C_L\) is a smooth conic with an \(L\)-point. As \(L/k\) is purely transcendental of degree six, \(V'\) is birational to \(\mathbb P^7_k\).
Geometric integrality of \(C\) implies that \(k(V)\otimes_{K_2}L\) is a domain. It is two-dimensional over \(k(V)\), so it is a field and equals \(k(V')\). Thus the projection \(V'\dashrightarrow V\) has degree two.

The same king of base-change argument works for the degree nine parametrisation, with a cubic surface in place of the conic. We just give a sketch:
\begin{enumerate}
    \item[$\bullet$] Project to the base with function field \(K_3=k(s,t,z,v_1,v_2)\). The generic fibre is a smooth, geometrically integral cubic surface \(S\).
    \item[$\bullet$] Adjoin \(\sigma^3=s\) and \(\tau^3=t\). The extension \(L_3=K_3(\sigma,\tau)=k(\sigma,\tau,z,v_1,v_2)\) has degree \(9\) and is purely transcendental over \(k\). Over \(L_3\), the two skew lines exhibited in the proof make \(S_{L_3}\) rational by the secant construction.
    \item[$\bullet$] The base-changed total space therefore has function field \(L_3(x,y)\), so it is birational to \(\mathbb P^7_k\). Geometric integrality of \(S\) makes \(k(V)\otimes_{K_3}L_3\) a field of degree \(9\) over \(k(V)\). Thus the map back to \(V\) has degree \(9\).
\end{enumerate}
\end{proof}
By Lemma \ref{lemma_coprime_p_retract_rat} this implies that $V$ is $p$-retract rational for all primes $p$. It remains to show that $R(\tilde V)>1$. The special fiber $Y$ has two components $X_1=\{ N(w)-z_0^3=0=z_0^2-az_1^2\}$ and $X_2=\{N(w)-z_0^3=0=Q(v)\}$. 
\begin{lemma}\label{lemma:connecting}
There is no chain of rational curves contained in $Y_{k(X_1)}$ that connects $\eta_{X_1}\in X_1(k(X_1))$ with a point in $X_2(k(X_1))$.
\end{lemma}
\begin{proof}
    On the open subscheme $X_1^\circ=X_1-\{z_1=0\}$ we define the morphim 
    \begin{align*}
        p:X_1^\circ&\rightarrow \bb P(1,1,1,3).\\
(s,t,[z:w],[v])&\mapsto [1:s:t:z_0/z_1]
    \end{align*}
    One can see that the image of this map lies in the $K3$ surface 
    $S=\{u^2=x_0^6+x_1^6+x_2^6\}$ where $u$ is the weight $3$ coordinate. Consider the classes
\[
\alpha=(s,t)_2\in H^2(k(S),\mu_2^{\otimes 2}),
\,\,\,\,\beta=(s,t)_3\in H^2(k(S),\mu_3^{\otimes 2})
\]
which are both nontrivial (see this for example by taking the residue with respect to $x_0$). Note that the generic fiber of $p$ can be expressed as the the smooth geometrically integral $k(S)$-variety defined by $\{N(w)=1\}\times \bb A^2_{K(S)}$ in $\bb A^5_{k(S)}\times \bb A^2_{k(S)}$, hence by \cite[Lem. 5.4.6]{GilleSzamuely2006}
\[
H^2(k(S),\mu_i^{\otimes 2})\hookrightarrow H^2(k(X_1),\mu_i^{\otimes 2}),\,\,\, i=2,3.
\] are injective and $\alpha, \beta$ give nontrivial classes in $k(X_2)$ which are unramified over $k(S)$ (see f.e. \cite[Prop. 4.7]{Schreiedersurvey}). Let $\tau\colon W\to X_1$ be a projective resolution of the closure of the graph of $p$. Over a sufficiently small dense open subset of $\bb A^2_{s,t}$, set by abuse of notation
\[
U=X_1\setminus
\bigl(\{z_1=0\}\cup(X_1\cap X_2)\bigr).
\]
We may assume that $U$ is smooth and that $\tau$ is an isomorphism over $U$. Set
$E=W\setminus \tau^{-1}(U)$.
Every irreducible component of $E_{k(S)}$ maps either to $X_1\cap X_2$ or to $\{z_1=0\}$.
In the former case its points induce rational points on the conic
$\{v_0^2-sv_1^2-tv_2^2=0\}$ and hence $\alpha$ evaluates trivially on these points use the norm for symbols.In the latter case, since $z_1=0$ implies $z_0=0$, its points induce rational points on the norm hypersurface
\[
\mathrm{Nm}_{k(S)(\sqrt[3]s)/k(S)}(w_0+w_1\sqrt[3]s+w_2\sqrt[3]{s^2})=tw_3^3.
\]
By the same criterion, $\beta$ evaluates trivially on these points. Since $S$ is not uniruled and $U\cap X_2=\varnothing$ Theorem \ref{theorem:lessvanishing} and Remark \ref{remark:compoenentsincriterium} give the claim.
\end{proof}
Putting together Lemma \ref{lemma:connecting} and Proposition \ref{proposition:specialisation} shows that $R(\tilde V)>1$ as desired, thereby concluding the proof.
\end{proof}

\section{Further applications: hypersurfaces with torsion order equal to $1$}\label{section_hypersurf_with dod}

The question if there are  'special' Fano hypersurfaces which admit a decomposition of the diagonal is in some sense orthogonal to the question if a very general Fano hypersurfaces does not admit a decomposition of the diagonal. To be more precise, it is difficult to show that a very general hypersurface of low degree (i.o.w. of large index) does not admit a decomposition of the diagonal. On the other hand it seems to be difficult to show that there exist hypersurfaces of large degree (i.o.w. of small index) which admit a decomposition of the diagonal. 
Colliot-Th\' el\`ene \cite{CT_cubics2017} and Voisin \cite[Thm. 1.7, Thm. 5.6]{Voisin_Cubics2017} have shown the existence of a decomposition of the diagonal for certain cubics and in Section \ref{subsection_cubic} we give more examples. In Section \ref{subsection_fermat_tor_1} we give examples of Fermat hypersurfaces of arbitrarily high degree which admit a decomposition of the diagonal but still its degree needs to be roughly half its dimension.

In this section let $k$ be an algebraically closed field.
\subsection{Cubics with $\Tor=1$}\label{subsection_cubic}
Smooth cubics are birational to conic bundles over projective spaces and therefore by Proposition \ref{lemma:divisibility} their torsion order divides $2$.
Hence a sufficient condition for them to admit a decomposition of the diagonal is to have odd torsion order. One way to show this is by constructing an odd degree unirational parametrisation. Such cubics were found by Colliot-Th\' el\`ene \cite{CT_cubics2017} in dimension at least $4$ and by Song Yang--Yu--Zhu \cite{YangYu2025} in dimension $3$. 
Using Corollary \ref{corollary_dod_field_extension} we find many smooth cubic hypersurfaces that admit a decomposition.
\begin{proposition}\label{prop:cubicswithdod}
    Let $n\geq 2$ and $k$ of characteristic different from $3$ let \[
    X=\{h(x_0,x_1,x_2)+f(x_3,...,x_{n+1})=0\}\subset \bb P_k^{n+1}
    \]
    be a smooth cubic hypersurface, where $h$ defines a smooth plane cubic. Then $\Tor(X)=1$.
\end{proposition}
\begin{proof}
    As mentioned above $\Tor(X)\mid 2$, so it is enough to prove that $\Tor(X)$ is also odd. Consider the projection $X\dashrightarrow \bb P_k^{n-2}$ given by forgetting the first three coordinates. Its base locus is the plance cubic
\[
E=X\cap\{x_3=\cdots=x_{n+1}=0\}
  =\{h(x_0,x_1,x_2)=0\}\subset\mathbb P_k^2.
\] Let $\pi:\Tilde{X}\to \bb P^{n-2}_k$ be the resolution of indeterminacies obtained by blowing $E$ up. The generic fiber $Q$ of $\bb \pi$ is defined by the cubic surface 
    \[
    \{h(x_0,x_1,x_2)+fX^3=0\}\subset \bb P^3_{k(\bb P^{n-2})}\,\,\,\text{for}\,\,\,f\in k(\bb P^{n-2})^\times
    \]
    where $X$ denotes the extra coordinate coming from the ambient blow up.
    Consider the finite field extension $k(\bb P^{n-2})(\sqrt[3]{f})/k(\bb P^{n-2})$. The extension has odd degree and the base change $Q_{k(\bb P^{n-2})(\sqrt[3]{f})}$ is clearly rational as it is the base change of a smooth cubic surface over the algebraically closed field $k$. 
\end{proof}
\begin{remark}
    It would be interesting to know if the cubics treated in Proposition \ref{prop:cubicswithdod} admit an odd degree unirational parametrisation.
    In the special case that $n\geq 4$ and if the equation $f$ can be written as a sum of disjoint forms with three variables Colliot-Th\' el\`ene constructs such parametrisations in \cite[Thm 2.2]{CT_cubics2017}.
\end{remark}



\subsection{Torsion orders of Fermat hypersurfaces}\label{subsection_fermat_tor_1}

By the work of Chatzistamatiou--Levine \cite[Prop. 4.1]{ChatzistamatiouLevine} a reduced hypersurface $X_d\subset \bb P_k^{n+1}$ of degree $d\leq n+1$ satisfies $\Tor(X_d)\mid d!$. 
For Fermat hypersurfaces we can improve the latter upper bound drastically. 
\begin{lemma}\label{proplemma:Fermatdodbound}
    Let $n\geq 2$ and $\Char k\nmid d$ . If $d\leq n+1$ then $\Tor^{\bb Z[\frac{1}{d}]} (F_{d,n})=1$.
\end{lemma}
\begin{proof} Our strategy is to apply Lemma \ref{lemma:torenough}.
Let \(H=\{1\}\), \(A=\mathbb Z[1/d]\) and \(d_i=1\).
Choose \(d\) coordinates indexed by \(J=\{0,\ldots,d-1\}\). Fix a primitive \(d\)-th root \(\zeta\), and let \(g_i\) scale coordinate \(i\) by \(\zeta\). We consider the group \(G=\langle g_i:i\in J\rangle\) acting on $F_{d,n}$. For each nonempty \(I\subseteq J\), put
\[
H_I=\left\langle\prod_{i\in I}g_i\right\rangle.
\]
Since \(d\le n+1\), the complementary block \(I^c\) is nonempty.

By Lemma \ref{lemma:torenough}, it suffices to verify that 
\begin{enumerate}
        \item $N(1)\in \cal I(H_1,\dots,H_n)\subset A[G]$, and
        \item each quotient $X/H_i$ has a smooth projective model $X_{H_i}$ with $\Tor^A(X_{H_i})\mid 1$. 
    \end{enumerate}

    Let us first verify (ii): just like in the proof of Lemma \ref{lemma_characters_sum_or_entry_0}, one sees that the map
\[
F_{d,n}/H_I\dashrightarrow
\mathbb P^{|I|-1}\times\mathbb P^{|I^c|-1},
\qquad
[x]\longmapsto ([x_I],[x_{I^c}])
\]
is birational. This immediately implies that $\Tor^A(X_{H_i})\mid 1$.

Next we show (i). The assertion is that the unit ideal is generated by the norms of the $H_i$, i.e.
\[
1\in \mathcal I_A:=\sum_{\varnothing\ne I\subseteq J} A[G]\,N(H_I).
\]
For each \(r\in J\), the product \(\prod_{i\in J}(1-g_i^{r-i})\) is zero because of the factor indexed by \(i=r\). Expanding and summing over all \(r\) gives the identity
\begin{equation}\label{equation_1_in_norm_ideal}
0=d+\sum_{\varnothing\ne I\subseteq J}
(-1)^{|I|}
\left(\prod_{i\in I}g_i^{-i}\right)N(H_I) 
\end{equation}
in $\bb Z[G]$.
Since \(d\) is invertible in \(A\), this implies that \(N(\{1\})=1\) is contained in the ideal generated by the \(N(H_I)\) in \(A[G]\).
\end{proof}

\begin{proposition}\label{prop:Fermatdodbound}
    Let $n\geq 2$, $\Char k\nmid d$.
    \begin{enumerate}
        \item If $d\leq n+1$ then $\Tor(F_{d,n})\mid d$. \item If $d\leq n+1$ and if additionally $2d\leq n+4$ then also $\Tor (F_{d,n})\mid (d-1)!$
    \end{enumerate} 
\end{proposition}
\begin{proof}
   For the first statement we keep the notation of the proof of Lemma \ref{proplemma:Fermatdodbound} and for any field extension $L/k$ consider the composition
   \[
N(H_I):A_0(X_L)
\xrightarrow{q_{I*}}
A_0((X_{H_I})_L)
\xrightarrow{q_I^*}
A_0(X_L),
\]
where $q_I:X\to X_{H_I}$ is the canonical rational map. Since $X_{H_I}$ is rational, $A_0((X_{H_I})_L)=0$ and therefore $N(H_I)=0$. By (\ref{equation_1_in_norm_ideal}) this implies that $dA_0(X_L)=0$ for all $L/k$ and therefore $\Tor(F_{d,n})\mid d$.

For the second statement, one notes the following: let $\lambda\in k$ such that $\lambda^d=-1$. Then since $2(d-1)\leq n+2$, there exists a linear subspace 
$$\Lambda:=\{[u_0:\lambda u_0:\dots u_{d-2}:\lambda u_{d-2}:0\dots :0]\}\cong \bb P^{d-2}_k\subset F_d.$$
Projecting from $\Lambda$ gives a rational map $F_{d,n}\dashrightarrow B=\bb P^{n-d+2}_k$ whose generic fiber $Y\subset \bb P^{d-1}_{k(B)}$ is of degree $d-1$. The statement then follows from Proposition \ref{lemma:divisibility} and \cite[Prop. 4.1]{ChatzistamatiouLevine}.
\end{proof}
\begin{corollary}\label{corollary:Fermatprime}
   Let $n\geq 2$, $\Char k\nmid d$. A Fermat hypersurface $F_{d,n}$ with $2d\leq n+4$ and $d$ prime admits a decomposition of the diagonal.
\end{corollary}
\begin{proof}
    This follows from Proposition \ref{prop:Fermatdodbound}. Since \(d\) is prime, $\operatorname{Tor}(F_{d,n})
\mid \mathrm{gcd}(d,(d-1)!)=1$. 
\end{proof}

For $d=3$ the statement of Corollary \ref{corollary:Fermatprime} also follows from Proposition \ref{prop:cubicswithdod}. 
 Already for $d=4$ and $n\geq 3$ it is unclear if $F_{{4,n}}$ admits a decomposition or not. 

Combining Proposition \ref{prop:Fermatdodbound} with information about unirational parametrisations allows to obtain a clearer picture for Fermat hypersurfaces positive characteristic in certain degrees.
\begin{corollary}\label{corollary:fermattor}
    Assume that $\Char k=p>0$ and $n\geq 2$. For $\nu\geq 1$ then the Fermat hypersurface $F_{p^\nu+1,n}\subset \bb P^{n+1}_k$ falls in one of the two cases  
    \begin{enumerate}
        \item If $p^\nu\leq n$, then $\Tor(F_{p^\nu+1,n})=1$.
        \item If $p^\nu\geq n+1$, then $\Tor(F_{p^\nu+1,n})=p^i$ for some $1\leq i\leq \nu$.
    \end{enumerate} 
\end{corollary}
\begin{proof}
    By the work of Shimada \cite[Thm. 1]{Shimadaunirationality} (see also \cite{Shiodakatsura} and \cite{Shiodasurfaces}) the hypersurface $F_{p^\nu+1,n}$ admits a unirational parametrisation 
    $\bb P^n_k\dashrightarrow F_{p^\nu+1,n}$ of degree $p^\nu$ and therefore $\Tor (F_{p^\nu+1,n})\mid p^\nu$. By Proposition \ref{prop:Fermatdodbound} if $p^\nu\leq n$ then we also have that $\Tor (F_{p^\nu+1,n})\mid p^\nu+1$ which implies the claim. 
    
    If $p^\nu\geq n+1$ then $H^0(F_{p^\nu+1,n}, \Omega^n_{F_{p^\nu+1,n}}=\roi_{F_{p^\nu+1,n}}(p^v-n-1))\neq 0$ and the claim follows from Proposition \ref{prop:formsTor}.
\end{proof}
\begin{remark}
    Corollary \ref{corollary:fermattor}(i) partially addresses a discussion on a Mathoverflow post \cite{BenC2023Fermat} where it is asked which values can $\Tor (F_{p^\nu+1})$ attain. It would be interesting to get a more precise value for case $(ii)$ of Corollary \ref{corollary:fermattor}.
\end{remark}


\section{Questions}
\label{section_bloch_conj}
In this section we state some conjectures and questions.

To motivate the following conjecture, let us recall the higher-dimensional Bloch conjecture: it say that
\[
H^i(X,\mathcal O_X)=0\ \text{for all }i>0
\quad\Longrightarrow\quad
\mathrm{CH}_0(X)\cong\mathbb Z.
\]
In \cite[Conj.  19]{Voisin_Lectures_Annals}, this conjecture is stated with rational coefficients, but \(H^1(X,\mathcal O_X)=0\) implies that \(\operatorname{Alb}(X)=0\) and Roitman’s torsion theorem identifies the torsion in \(A_0(X)\) with the torsion in \(\operatorname{Alb}(X)(\mathbb C)\), so \(A_0(X)\) is torsion-free. The assumption of Bloch's conjecture is satisfied for rationally connected varieties. However, since there are rationally connected varieties which do not admit a decomposition of the diagonal, we cannot expect to replace the implication by ''universally $\CH_0$-trivial''. The following conjecture singles out important special cases, where this implication nevertheless holds.
\cohomologicalcriterion*
\begin{remark}
    Note that the assertion of Conjecture \ref{theorem:cohomologicalcriterion} follows from Proposition \ref{prop:Fermatdodbound} in the Fano range $d\leq n_j+1$ with $H=(0)$.
\end{remark}

\begin{question}\label{question:Rnotretract}
    Are there smooth complex projective varieties that are universally $R$-trivial and  retract irrational?
\end{question}
We believe that there are examples with the above mentioned properties. More speculatively we can ask an even stronger version of Question \ref{question:Rnotretract}
\begin{question}
    Are there smooth complex projective varieties that are universally $R$-trivial and not unirational?
\end{question}


\bibliographystyle{acm}
\bibliography{bibibi}

\end{document}